\documentclass[nopreprintline]{elsarticle}
\IfFileExists{lmodern.sty}{\usepackage{lmodern}}{}
\usepackage{amsmath,amssymb}

\usepackage{amsthm}
\usepackage[hidelinks,bookmarksnumbered]{hyperref}
\hypersetup{pdftitle={A negative answer to the Jones--Plotkin problem and the range of iterated integrals},
 pdfauthor={Wei Ji and Xiaoquan Xu},
 pdfsubject={MSC 2020: 06B35, 28A35, 28C15, 54B10, 68Q55},
 pdfkeywords={Jones--Plotkin problem, continuous valuation, probabilistic powerdomain,
 Scott topology, Fubini's theorem, spatial frame}}
\newcommand{\Vone}{\mathcal V_{\le 1}}

\newtheorem{theorem}{Theorem}
\newtheorem{lemma}[theorem]{Lemma}
\newtheorem{proposition}[theorem]{Proposition}
\newtheorem{corollary}[theorem]{Corollary}

\begin{document}
\begin{frontmatter}

\title{A negative answer to the Jones--Plotkin problem and the range of iterated integrals\tnoteref{funding}}
\tnotetext[funding]{This research was supported by the National Natural Science
Foundation of China (Grant Nos.~12471070 and~12071199).}
\author[guilin]{Wei Ji}
\author[nanchang]{Xiaoquan Xu\corref{cor}}
\ead{xiqxu2002@163.com}
\cortext[cor]{Corresponding author.}
\author[scu]{Chongyun Zhao}

\address[guilin]{School of Mathematics and Statistics, Guilin University of Technology, Guilin~541004,~China}
\address[nanchang]{School of Computer Information Engineering, Nanchang Institute of Technology, Nanchang~330044,~China}
\address[scu]{School of Mathematics, Sichuan University, Chengdu 610065, China}

\begin{abstract}
Jones and Plotkin asked whether the two canonical pairings of
continuous subprobability valuations on directed complete partial
orders always coincide. We prove in ZFC that they can differ,
confirming their conjecture. On the square of a spatial frame,
a single Scott open set gives iterated integrals $p$ and $1$ for
any prescribed $0<p<1$, with the same full-support probability
valuation in both variables. The construction uses Haar outer
measure on a finer Hausdorff sequential topology and a finite
orthogonality estimate that ensures continuity under directed
unions. The valuation on this Hausdorff space has no Borel measure
extension, answering a question of Alvarez-Manilla.
We then fix one full-support valuation on a spatial frame.
On each finite power of degree at least two, the vectors of integrals of Scott open
indicators, indexed by the orders of integration, are exactly
the zero vector and all strictly positive vectors in the unit
cube. The realizing opens can be chosen to preserve binary meets
and directed suprema. We also characterize comparison under
restriction, determine the range on intervals of opens and give
a finite path criterion for monotone selection in two coordinates.
With countably many variables, finite marginals give precisely
zero and all strictly positive lower semicontinuous functions
bounded by one on the space of linear orders. This description
fails for uncountable index~sets.
\end{abstract}

\end{frontmatter}

\section{Introduction}

Does the order of two independent probabilistic computations affect
their joint law? In the probabilistic powerdomain of Jones and
Plotkin \cite[Section~6, p.~190]{jp}, the two orders give canonical
pairing maps
\[
 \Vone(P)\times\Vone(Q)\ \longrightarrow\ \Vone(P\times Q).
\]
Here $P,Q$ are directed complete partial orders (dcpos) and
$\Vone(P)$ is the dcpo of continuous subprobability valuations
on the Scott space of $P$, ordered pointwise on opens. Write
$\sigma(P)$ for the Scott topology on $P$ and
$\Sigma P=(P,\sigma(P))$ for its Scott space. Whenever $\sigma(P)$
is regarded as a complete lattice, it is ordered by inclusion.
For $A\in\sigma(P\times Q)$ put $A_x=\{y:(x,y)\in A\}$ and
$A^y=\{x:(x,y)\in A\}$. At $(\xi,\zeta)$ the pairings assign to $A$
the respective values
\begin{equation}\label{orders}
 L(A)=\int_P\zeta(A_x)\,d\xi(x),\qquad
 R(A)=\int_Q\xi(A^y)\,d\zeta(y).
\end{equation}

\noindent\textbf{The Jones--Plotkin problem.}
\emph{Do $L$ and $R$ agree on every Scott open of $P\times Q$,
for all dcpos $P,Q$ and all continuous subprobability valuations
$\xi,\zeta$?}

\smallskip
The answer is negative. This confirms the conjecture of Jones and
Plotkin \cite[p.~190]{jp} that the general Fubini identity fails.
Equivalently, the continuous subprobability valuation monad on
$\mathbf{DCPO}$ is not commutative
\cite[Eq.~(4)]{jlp}. A single Scott-continuous indicator suffices
to distinguish the pairings. The counterexample even allows us to
take $P=Q$ and $\xi=\zeta$ with full support.

We say that $\xi$ and $\zeta$ \emph{commute} if $L=R$ on
$\sigma(P\times Q)$.
For nonzero finite masses we can normalize both valuations,
since the two integrals scale by the same factor. Zero mass is
trivial. We therefore work with probability valuations unless
otherwise stated. Equality on opens is equivalent to the identity
\[
 \int_P\!\left(\int_Q f(x,y)\,d\zeta(y)\right)d\xi(x)
 =
 \int_Q\!\left(\int_P f(x,y)\,d\xi(x)\right)d\zeta(y)
\]
for every Scott-continuous $f:P\times Q\to[0,\infty]$, by
Lemma~\ref{integration} and truncation.

\subsection{The counterexample and its range}

A spatial frame is a complete lattice isomorphic to the open-set
lattice of a topological space. We list variables from the
outermost integral to the innermost. For a permutation $\sigma$
of $\{1,\ldots,n\}$ let $I_\sigma(A)$ denote the integral of $1_A$
in that order, with the prescribed valuation in each variable.

\begin{theorem}[Noncommutation and the exact range]\label{range}
\leavevmode
\begin{enumerate}
\item[\textup{(i)}] There are a spatial frame $P_0$ and a Scott open
$A_0\subseteq P_0^2$ such that for every $0<p<1$ there is a
continuous probability valuation $\theta_p$ of full support on $P_0$
with
\[
       L(A_0)=p,\qquad R(A_0)=1\qquad(\xi=\zeta=\theta_p).
\]
\item[\textup{(ii)}] For any finite family of continuous probability
valuations on dcpos and any Scott open set of their ordered product,
the values $I_\sigma(A)$ are either all zero or all positive.
\item[\textup{(iii)}] There are a spatial frame $Z$ and a continuous
probability valuation $\gamma$ of full support on $Z$ such that for
every $n\ge2$, using $\gamma$ in each variable,
\[
 \bigl\{(I_\sigma(A))_{\sigma\in S_n}: A\in\sigma(Z^n)\bigr\}
       =\{\mathbf 0\}\cup(0,1]^{S_n}.
\]
Here $S_n$ is the symmetric group. On this range, ordered
coordinatewise, the realizing open can be chosen as a
Scott-continuous function of the vector preserving binary meets.
\end{enumerate}
\end{theorem}

In (i) the event is fixed and the valuation varies. In (iii)
the valuation is fixed and the event varies. Already for $n=2$
the same pair $(\gamma,\gamma)$ realizes every $(s,t)\in(0,1]^2$.
The supremum of the absolute differences is one, and (ii)
shows that this supremum cannot be attained. For a comparison with
iterated Lebesgue integrals, Shipman \cite[pp.~475--477]{shipman}
showed that if the real line is the union of a chain of Lebesgue
null sets, the $n!$ iterated integrals of a bounded nonnegative
function on $\mathbb R^n$ can have arbitrary prescribed values in
$[0,\infty]$. Our construction uses ZFC and realizes all values
allowed by (ii) for open indicators.

\subsection{Where the positive results apply}

Two approaches to the problem have yielded positive results.
One restricts the valuations. A continuous subprobability valuation
is \emph{central} if it commutes with every continuous subprobability
valuation on every dcpo. Jia, Lindenhovius, Mislove and Zamdzhiev
\cite[Theorem~21 in the extended version]{jlp} proved commutation when one valuation is
point-continuous. Jia, Mislove and Zamdzhiev
\cite[Theorem~4]{central} proved that continuous images of valuations
on core-compact spaces are central.

The other approach restricts the underlying orders. On the product
topology $\sigma(P)\times\sigma(Q)$ the two pairings always agree,
by the topological Fubini--Tonelli theorem
\cite[Proposition~4.1 in the preprint]{gljt}.
For finite valuations this follows directly from rectangles
(Lemma~\ref{integration}). Thus a sufficient condition is
\begin{equation}\label{compat}
               \sigma(P\times Q)=\sigma(P)\times\sigma(Q).
\end{equation}
Lawson and Xu \cite{lx} studied this equality using countably many
locally compact subspaces. Xu \cite[Proposition~4.4 and Theorem~4.8]{xu}
proved \eqref{compat} and the Fubini--Tonelli identity for all
continuous valuations on pairs of objects of a retract class
$\mathbf R$. Its objects are Scott-continuous retracts of products
of nonempty dcpos with countable complete test families, all but
finitely many factors having least elements. Such a family tests
Scott openness of upper sets using only its specified directed sets.

Xu \cite[Theorems~4.5, 5.2 and~5.12]{xuf} proved closure of
$\mathbf R$ under products with at most finitely many nonpointed
factors. For $P\in\mathbf R$, the dcpo of Scott-continuous maps
$[P\to\mathbf 2]\cong\sigma(P)$, where $\mathbf 2=\{0<1\}$,
belongs to $\mathbf R$ exactly when $\Sigma P$ is core-compact,
that is, when its open-set lattice is continuous. Moreover, no full enlargement of $\mathbf R$ in $\mathbf{DCPO}$
can be both cartesian closed and satisfy \eqref{compat} for all
its pairs. Ji and Xu \cite[Corollary~3.7 and Theorem~6.1]{jixu}
obtained a strictly larger class $\mathbf E$ with compatible finite
Scott products by including dcpos with core-compact Scott spaces
and stochastic orders of probability laws on countable pointed exact
dcpos, and closing under finite products and retracts. In particular,
their results cover the subprobability valuation dcpos of all positive
finite powers of Johnstone's dcpo.

A failure of \eqref{compat} provides an open outside the product
topology. The further task is to find valuations that distinguish
the two orders on such an open. We do this for the membership
relation used in the study of function spaces
\cite[Lemma~5.1]{xuf}. Section~\ref{prelim} explains why this
relation is a universal test. Section~\ref{jpstep} shows that our relation
has empty product interior and is not even Borel for the product
topology.

\subsection{The evaluation construction}

\begin{theorem}[Evaluation on opens of full value]\label{main}
There are dcpos $X,Y$, a Scott open set $W\subseteq X\times Y$
and a continuous probability valuation $\mu$ on $X$ such that,
for every $0<p<1$, there is a continuous probability valuation
$\alpha=\alpha_p$ on $Y$ with
\[
 \int_X\alpha(W_D)\,d\mu(D)=p,\qquad
 \mu(W^V)=1\quad(V\in Y).
\]
One can take $X$ to be the lattice of Scott open sets of $Y$
and $W$ to be the evaluation relation. The valuation $\alpha$
extends to a Borel probability measure on $\Sigma Y$, whereas
$\mu$ has no such extension on $\Sigma X$.

For the same $X,Y,W,\mu$ and $p$ there is a continuous probability
valuation $\beta$ on $Y$ with the following two properties.
\begin{enumerate}
\item[(i)] As $\theta$ ranges over continuous valuations with
$\theta(U)\le\beta(U)$ for every Scott open $U$, the pairs
\[
 \left(\int_X\theta(W_D)\,d\mu(D),\
       \int_Y\mu(W^V)\,d\theta(V)\right)
\]
form exactly $\{(0,0)\}\cup\{(s,t):0<t\le1,\ 0<s\le pt\}$.
The pair for $\beta$ is $(p,1)$.
\item[(ii)] There is a Borel probability extension of $\beta$ on
$\Sigma Y$ which, on any prescribed countable family of Borel sets,
agrees with a Borel probability whose restriction to the opens
is a central valuation dominating $\beta$.
\end{enumerate}
\end{theorem}

For $p=1/2$ the two values are $1/2$ and $1$. To see the
mechanism, let $Y$ consist of the opens of value one for a
probability valuation $m$ on a sequential space $S$. A point $x$
determines a Scott open $E_x=\{V\in Y:x\in V\}$. Take $\mu$ to be
the law of $E_x$ under $m$. Every $V\in Y$ belongs to $E_x$ with
$m$-value one. It remains to arrange $\alpha(E_x)=p$ for every
$x$, while preserving continuity of $\alpha$ under arbitrary
directed unions.

Section~\ref{haar} refines the topology of a compact group so that
Haar outer measure is a continuous valuation on the new opens.
The resulting Hausdorff sequential space also answers the Borel
extension question of Alvarez-Manilla \cite[Problem~5]{problems},
recalled by Fritz, Perrone and Rezagholi \cite[Section~4.1]{fpr}.
Section~\ref{blocks} uses a finite orthogonality estimate to choose
one exceptional set before any of the small sets it must control
are specified. This order of quantifiers is used in
Lemma~\ref{stability} to construct $\alpha$. The proof of the
negative answer ends in Section~\ref{jpstep}. It uses neither
the refinement to $\beta$ nor any subsequent range or selection
theorem.

For $\beta$ we arrange that the points omitted in each sample
form a set of Haar measure $1-p$. The sharp bound in
Theorem~\ref{main}(i) implies that no nonzero central valuation
lies below $\beta$, while (ii) shows that countably many open-set
values cannot detect centrality. Theorems~\ref{local} and~\ref{power} give
a local comparison criterion for additive components and a test
by countable repetition. Section~\ref{binarysec} proves
Theorem~\ref{range}(iii) directly from a family of two-variable
events. Theorem~\ref{enlarge} characterizes the joint range on
intervals of opens and reduces global monotone selection to tests
on triples. Proposition~\ref{fence} and Theorem~\ref{paths}
explain why prescribed subsets can require arbitrarily large tests. Theorem~\ref{infinite} treats arbitrary
linear orders via finite marginals and shows where countability
is essential.
Finally, Section~\ref{components} fixes $W$ and varies normalized
components of $\mu,\beta$. Replacing either valuation alone leaves
$(p,1)$ unchanged. Varying both gives exactly $(0,1]\times\{1\}$.

\section{Integration and evaluation}\label{prelim}

A directed family is nonempty and each pair has an upper bound
in the family. A dcpo has suprema of all directed families.
A Scott open set is an upper set that meets every directed family
whose supremum it contains. A Scott-continuous map is monotone
and preserves directed suprema. All products of dcpos carry the
coordinatewise order and its Scott topology unless specified otherwise.
The notation $\sigma(P)\times\sigma(Q)$ denotes the product topology
of the Scott spaces $\Sigma P$ and $\Sigma Q$. An open in this topology
will be called \emph{product-open}. A dcpo with a least element is
called \emph{pointed}.

A continuous probability valuation $m$ on a space $S$ is a monotone
function on its open sets with values in $[0,1]$ such that
$m(\varnothing)=0$, $m(S)=1$,
\[
 m(U)+m(V)=m(U\cup V)+m(U\cap V),\qquad
 m\Bigl(\bigcup_i U_i\Bigr)=\sup_i m(U_i),
\]
the last identity being required for directed families. We call
the first displayed identity modularity. For a continuous map $f$ we write
$f_*m(U)=m(f^{-1}(U))$. The point valuation at $x$ is denoted
by $\delta_x$. We also use finite continuous valuations, allowing
arbitrary finite total mass and nonnegative values. A subprobability
valuation has total mass at most one. Throughout, a valuation on a
dcpo is defined on its Scott opens. A Borel extension is a countably
additive measure on the Borel sets of the stated topology agreeing
with the valuation on opens.

\subsection{Integration in a fixed order}

For a nonnegative lower semicontinuous function $g$ we use the layer
integral $\int g\,dm=\int_0^\infty m(\{g>t\})\,dt$.
On a dcpo, lower semicontinuity for the Scott topology is equivalent
to Scott continuity into $[0,\infty]$ with its usual order.

\begin{lemma}\label{integration}
For a finite continuous valuation, integration on bounded
nonnegative lower semicontinuous functions is
additive, positively homogeneous and preserves directed suprema with a
common bound. Integrating out any one variable of a bounded nonnegative
Scott-continuous function on a product of dcpos leaves a Scott-continuous
function of the other variables. Integrating open indicators
in a fixed order on a finite product gives a continuous valuation
whose mass is the product of the masses. In particular, probability
valuations give a probability valuation.
\end{lemma}
\begin{proof}
For a common positive integer bound $b$, the sums
\[
 2^{-k}\sum_{j=1}^{b2^k}m(\{g>j2^{-k}\})
\]
increase to the integral. Each sum preserves directed suprema by
continuity on opens, since finitely many thresholds admit a common
approximating index. Homogeneity follows by rescaling the thresholds.

For a finite list of opens let $K_j$ be the open where at least
$j$ of them occur, with $K_0=S$. Then $\sum_{j\ge1}m(K_j)$ is the
sum of the individual values. Indeed adjoining $U$ replaces $K_j$
by $K_j\cup(K_{j-1}\cap U)$. The extra terms in the modular identity
telescope to $m(U)$. This proves additivity for sums of equal-weight
open indicators. Approximate two functions from below by
$2^{-k}\sum_{j=1}^{b2^k}1_{\{g>j2^{-k}\}}$ on the same mesh and pass
to the supremum.

Sections at a directed supremum are pointwise suprema of the sections.
This gives the assertion about integration in one variable. Applying
the preceding properties to the modular identity for indicators and
to directed unions proves modularity and continuity of the iterated
law. Integrating the constant one gives its mass.
\end{proof}

The same dyadic approximation shows that integrating a bounded
nonnegative Scott-continuous function against this law gives the
corresponding nested integral. In particular, we may group
consecutive variables without changing their order. We will also
use the change of variables formula
$\int g\,d(f_*m)=\int g\circ f\,dm$, which follows at each level
from the definition of $f_*m$.

Thus commutation on opens implies commutation on bounded nonnegative
Scott-continuous functions by the same approximations, and on all
nonnegative ones by truncation. In particular, for a finite union
of open rectangles the two values in \eqref{orders} agree by
inclusion-exclusion. Arbitrary unions follow by continuity.

The support of $m$ consists of the points whose every open neighbourhood
has positive value. The union of all null opens is null, by modularity
and directed continuity. Thus an open has positive value exactly when
it meets the support. Also $\int g\,dm>0$ exactly when $\{g>0\}$
has positive value, as this set is the increasing union of
$\{g>1/n\}$ for $n\ge1$. Applying these observations successively
shows that $I_\sigma(A)>0$ exactly when $A$ meets the product of
the supports. This proves Theorem~\ref{range}(ii).

\subsection{Evaluation on opens of full value}

Fix a dcpo $Q$ and put
$W_Q=\{(D,y)\in\sigma(Q)\times Q:y\in D\}$.
For every $A\in\sigma(P\times Q)$ the section map
$s_A:P\to\sigma(Q)$, $s_A(x)=A_x$, is Scott continuous, since
$A_{\sup_i x_i}=\bigcup_i A_{x_i}$ for directed families. Moreover
\[
       A=(s_A\times\mathrm{id}_Q)^{-1}(W_Q).
\]
The relation $W_Q$ is Scott open by the directed-pair argument
in Lemma~\ref{eval} below. Change of variables shows that the
two orders on $A$ for $\xi,\zeta$ are precisely the corresponding
orders on $W_Q$ for $(s_A)_*\xi,\zeta$. Thus $\zeta$ is central
if and only if it commutes on this single event with every
probability valuation on $\sigma(Q)$. Our task is to find a
$Q$ and a pair of valuations that fail this test.

A space is sequential if a set is open whenever every sequence
converging to a point of the set is eventually in it. Let $S$ be
such a space. Let $m$ be a continuous probability valuation on $S$.
Put
\begin{equation}\label{spaces}
 \begin{split}
 Y&=\{V\subseteq S: V\text{ is open and }m(V)=1\},\\
 X&=\sigma(Y),\qquad W=\{(D,V)\in X\times Y: V\in D\}.
 \end{split}
\end{equation}
The order on $Y$ is inclusion. Both $X$ and $Y$ have directed
suprema given by unions. For each $x\in S$ put
\[
                  E_x=\{V\in Y:x\in V\}\in X .
\]
Indeed, membership of $x$ in a directed union is witnessed by
one member. In what follows we take $Q=Y$ and $W=W_Y$.

\begin{lemma}\label{eval}
The map $e:S\to\Sigma X$, $e(x)=E_x$, is continuous and $W$ is
Scott open in $X\times Y$. The continuous probability valuation
$\mu=e_*m$ satisfies $\mu(W^V)=1$ for every $V\in Y$. If
$\alpha$ is a continuous probability valuation on $Y$ with
$\alpha(E_x)=p$ for all $x$, the first integral in \eqref{orders}
equals $p$.
\end{lemma}
\begin{proof}
If $x_j\to x$, the sets $C_j=\{x\}\cup\{x_i:i\ge j\}$ are compact.
Thus $D_j=\{V\in Y:C_j\subseteq V\}$ is Scott open, since a directed
open cover of $C_j$ has a member covering it. The $D_j$ increase to
$E_x$. Any Scott neighbourhood of $E_x$ contains some $D_j$ and
therefore contains all $E_{x_i}$ with $i\ge j$. This proves
continuity by sequentiality.

The set $W$ is upper. If the supremum of a directed family
$(D_i,V_i)$ is in $W$, then $\bigcup_i V_i\in D_j$ for some $j$.
Hence $V_k\in D_j$ for some $k$, and a common upper bound of the two
pairs in the family is in $W$. Finally $e^{-1}(W^V)=V$, while
$e^{-1}\{D:\alpha(D)>t\}$ is $S$ for $t<p$ and empty for $t\ge p$.
\end{proof}

\section{Haar outer measure on a finer topology}\label{haar}

Let $b_0<b_1<\cdots$ be primes. Their sizes will be chosen in
Section~\ref{blocks}. Write
\[
 G_n=\mathbb Z/b_n\mathbb Z,\qquad T=\prod_{n\ge0}G_n,\qquad
 H=\bigoplus_{n\ge0}G_n,\qquad F=T/H .
\]
Write $\pi:T\to F$ for the quotient. Multiplication by a nonzero
integer is bijective on all but finitely many $G_n$. It is therefore
bijective on $F$, making $F$ a vector space over $\mathbb Q$.
In particular two points of $T$ have the same image in $F$ if and
only if they differ in finitely many coordinates.

By ordinary topology on $T$ we mean the product topology of the
finite discrete groups. Let $\lambda$ be its uniform product
probability and $\lambda^*$ the corresponding outer measure, defined using
ordinary Borel covers. We keep this probability space distinct from
the finer topology defined below. Its new opens need not be ordinary
Borel sets.
A cylinder specifies a finite initial segment. For both this product
and the product of finite probability spaces used below, we use
ordinary Borel probabilities. They can be obtained by successively
subdividing $[0,1)$ into half-open intervals in the prescribed
proportions and reading the successive labels. Two finite Borel
measures agreeing on cylinders agree on all Borel sets. Indeed,
for their sum the sets approximable in measure by finite unions of
cylinders form a $\sigma$-algebra. For countable unions first
truncate to a finite union and then approximate its terms.
In particular, translations of $T$ preserve $\lambda$.

\begin{lemma}\label{orbit}
If $C\subseteq T$ is an ordinary Borel set of positive measure,
then $t+H$ meets $C$ for almost every $t$.
\end{lemma}
\begin{proof}
The set $L=C+H$ is Borel since $H$ is countable. The cylinders
of a given length are translates of one another by elements of
$H$, and $L$ is invariant under these translations. Thus
$\lambda(L\cap D)=\lambda(L)\lambda(D)$ for every cylinder $D$,
hence for every Borel $D$. Taking $D=L$ gives $\lambda(L)=1$
since $\lambda(L)>0$.
\end{proof}

For $x,z\in T$ write $[x]=x+H$ and set
\[
             C_j(x,z)=[x+jz]\cup[z+jx]\qquad(j=1,2,\ldots).
\]
The symmetry of these sets will allow two neighbourhoods to use
the same orbit. Declare $O\subseteq T$ to be $\tau$-open if
for every $x\in O$ and every $z\in T$ there is a cylinder $D$
containing $x$ such that
\begin{equation}\label{tau}
                   D\cap C_j(x,z)\subseteq O
                   \quad\text{for all sufficiently large }j.
\end{equation}
The cylinder and the threshold may depend on both $x$ and $z$.
Taking intersections of cylinders and maxima of thresholds verifies
closure under finite intersections. Arbitrary unions are immediate.
This topology contains the ordinary topology, so $S=(T,\tau)$ is
Hausdorff.

\begin{lemma}\label{seq}
The space $S$ is sequential, and $\pi^{-1}(N)$ is closed in $S$
for every linear subspace $N$ of $F$.
\end{lemma}
\begin{proof}
If $O$ fails \eqref{tau} at $x\in O$ for some $z$, take
$j_n\ge n+1$ and $x_n\in C_{j_n}(x,z)\setminus O$ agreeing
with $x$ in the first $n$ coordinates. Applying \eqref{tau} to
each neighbourhood of $x$ with this same $z$ gives $x_n\to x$ in $S$.

If $\pi x\notin N$, each of $\pi x+j\pi z$ and $\pi z+j\pi x$
belongs to $N$ for at most one index $j$. Indeed, two indices for
either expression would give $\pi x\in N$ by subtraction and
division by a nonzero integer. Hence the complement of $\pi^{-1}(N)$
satisfies \eqref{tau}.
\end{proof}

\begin{proposition}\label{outer}
The rule $m(O)=\lambda^*(O)$ on the open sets of $S$ is a continuous
probability valuation.
\end{proposition}
\begin{proof}
For a $\tau$-open $O$ let $O^*$ be the union of all ordinary cylinders
$D$ with $\lambda^*(O\cap D)=\lambda(D)$. Equivalently, every positive
Borel subset of such a cylinder meets $O$. Indeed, a Borel cover of $O\cap D$ of measure less than
$\lambda(D)$ would leave a positive Borel subset of $D$ disjoint
from $O$, and conversely. Borel sets in this proof refer to the
ordinary topology.

First $O\subseteq O^*$. Otherwise fix $x\in O\setminus O^*$.
In the length-$n$ cylinder about $x$ choose a positive Borel set
$B_n$ disjoint from $O$. By Lemma~\ref{orbit} and translation
invariance a single $z$ can be chosen so that $[z+jx]$ meets
$B_n$ for every $n$ and every $j\ge1$. Take $D$ from \eqref{tau}
and then $n$ large enough that $B_n\subseteq D$. Large $j$ now
give a contradiction.

Since cylinders form a countable base, every positive Borel subset
of $O^*$ meets $O$. In particular, $m(O)=\lambda(O^*)$, and
every nonempty $\tau$-open has positive $m$-value. More generally,
for any family of $\tau$-opens,
\begin{equation}\label{star}
       \lambda^*\Bigl(\bigcup_i O_i\Bigr)
             =\lambda\Bigl(\bigcup_i O_i^*\Bigr).
\end{equation}
Indeed the right-hand union covers the left-hand one, and any
positive Borel subset of the former has a positive intersection
with some defining cylinder. For a directed family the $O_i^*$
are directed by monotonicity. A countable subcover of their union
therefore proves directed continuity.

It remains to prove $(O\cap P)^*=O^*\cap P^*$. Let $A$ be any
positive Borel subset of $O^*\cap P^*$. Remove from $A$ all cylinders
$D$ with $\lambda(A\cap D)=0$. There are only countably many, so
the remainder $B$ has the same measure as $A$, and every cylinder
meeting $B$ meets it in positive measure. By Lemma~\ref{orbit},
\[
 G=\bigcap_{D\cap B\ne\varnothing}\bigl((B\cap D)+H\bigr),
\]
where $D$ ranges over cylinders, is a conull Borel set.

Since $B\subseteq P^*$, choose $y\in P\cap B\cap G$.
In \eqref{tau} at $y$ take $z=0$ to get a cylinder $D_y$ with
$[y]\cap D_y\subseteq P$. Now choose
\[
                x\in O\cap B\cap D_y\cap\bigcap_{j\ge1}(G-jy).
\]
This is possible because $B\cap D_y$ is a positive Borel subset
of $O^*$ and, for this fixed $y$, every $G-jy$ is conull.

Apply \eqref{tau} at $x$ with $z=y$ and shrink its cylinder $D_x$
to lie in $D_y$. Since $x\in B\cap D_x$ and $y\in G$, we may
choose $y'\in[y]\cap B\cap D_x$. Then $y'\in P$.
Apply \eqref{tau} at $y'$ with $z=x$, taking a cylinder
$D'\subseteq D_x$. For every $j\ge1$, $x+jy\in G$ and
$y'\in B\cap D'$, so $[x+jy]$ meets $B\cap D'$. The equality
$[x+jy]=[x+jy']$ follows from $y-y'\in H$. For $j$ beyond
both thresholds this orbit lies in $C_j(x,y)$ and $C_j(y',x)$.
Every point of its intersection with $B\cap D'$ therefore lies
in $O\cap P$.
Thus each cylinder in the ordinary open $O^*\cap P^*$ is a defining
cylinder for $(O\cap P)^*$. The opposite inclusion is monotonicity.
Modularity follows from \eqref{star} and the ordinary measure identity.
\end{proof}

\begin{proposition}\label{noextension}
The Hausdorff sequential space $S$ admits a sequence of open sets
of $m$-value one with empty intersection. In particular, $m$ has
no Borel probability extension.
\end{proposition}
\begin{proof}
Every proper subspace $N$ of $F$ gives a $\tau$-open set
$T\setminus\pi^{-1}(N)$ of full outer measure. Indeed, choose $v$
with $\pi v\notin N$. For any ordinary Borel set $C$ of positive
measure, Lemma~\ref{orbit} gives a $z$ such that both $z+H$ and
$z+v+H$ meet $C$. At least one orbit lies outside $\pi^{-1}(N)$.
Thus the complement of $\pi^{-1}(N)$ meets every positive ordinary
Borel set.

The quotient $F$ is uncountable since $H$ is countable. Fix a basis
over $\mathbb Q$ and choose countably infinitely many distinct basis
vectors. Let $U_i$ be the set of $x$ whose $i$th chosen coefficient
in $\pi x$ is nonzero. By the preceding paragraph $U_i\in Y$.
Their intersection is empty since every vector has finite support
in this basis. A probability measure extending $m$ would give the
intersection measure one.
\end{proof}

Proposition~\ref{noextension} answers both versions of Alvarez-Manilla's question
\cite[Problem~5]{problems}. The Hausdorff space $S$ is sober
and coherent, since compact subsets are closed and hence binary
intersections of compact saturated sets are compact.
For comparison, locally finite continuous valuations extend on
regular spaces and on locally compact sober spaces \cite{am,kl}.
Every continuous valuation extends on an LCS-complete space, that
is, a $G_\delta$ subspace of a locally compact sober space
\cite{lcs}. Thus $S$ cannot be LCS-complete.

One can see the failure of regularity directly. If $x\notin H$, any neighbourhood of $x$ contains
$[x]\cap D$ for a cylinder $D$ about $x$. Choose $h\in H\cap D$.
Every neighbourhood of $h$ meets $[x]\cap D$, by \eqref{tau}
with $z=x$ and the ordinary density of $[x+jh]=[x]$. Thus the
closure of the original neighbourhood meets the closed set $H$.

\section{Selecting the points to omit}\label{blocks}

We choose the primes $b_n$ so that two operations preserve smallness.
One is taking rational linear combinations modulo $H$. The other is
collecting the exceptional letters in finitely many probability tests.
Both estimates will hold for every choice of $p$ in Theorem~\ref{main}.

\subsection{Widths and small sets}

Throughout, $\mathbb N=\{0,1,\ldots\}$. Put
\[
 \Omega=\prod_{n\ge0}\{0,1\}^{G_n},\qquad
 \rho_n=2^{-n-1},\quad \eta_n=\rho_n-\rho_{n+1},\quad s_n=\rho_n^2.
\]
At stage $n$ the number of possible prefixes of length $n$ in
$\Omega$ is $d_n=\prod_{i<n}2^{b_i}$. Start with $w_{n,0}=2$.
For $0\le k\le n$, successively set
\[
 r_{n,k}=\sum_{i=0}^k w_{n,i},\qquad
 \delta_{n,k}=\eta_n2^{-k-2}
\]
and choose an integer
\begin{equation}\label{width}
 w_{n,k+1}>d_n r_{n,k}s_n^{-r_{n,k}}\delta_{n,k}^{-2}.
\end{equation}
In particular $w_{n,k+1}>w_{n,k}^{n+1}$, since
$s_n^{-r_{n,k}}=4^{(n+1)r_{n,k}}$.
Only then choose a prime $b_n>2^{n+2}w_{n,n+1}$ larger than its
predecessors.

For any fixed $k\ge0$ and sets $S_n\subseteq G_n$ of size at most
$w_{n,k}$ for $n\ge k$, call
\[
 Q(k,S)=\{x\in T:x_n\in S_n\text{ for all sufficiently large }n\}
\]
a box of level $k$. Let $\mathcal I$ consist of all subsets of
countable unions of boxes. It is a $\sigma$-ideal containing the
singletons. Its members have outer measure zero, since
$w_{n,k}/b_n<2^{-n-2}$ for $n\ge k$. A box can be moved to any
higher level by dropping finitely many constraints. Assign the boxes
in a countable cover successively to distinct levels at least as high
as their original levels. Filling unused levels with empty boxes gives
$A\subseteq\bigcup_{k\ge0}Q(k,S^k)$ for every $A\in\mathcal I$.

\begin{lemma}\label{span}
For $A\in\mathcal I$ the set
\[
          J_A=\pi^{-1}(\operatorname{span}_{\mathbb Q}\pi(A))
\]
is a $\tau$-closed member of $\mathcal I$ containing $A$.
\end{lemma}
\begin{proof}
Closedness follows from Lemma~\ref{seq}. The preimage of zero is
$H$, a single box. Cover $A$ by countably many boxes. Fix $d\ge1$
boxes from this cover, allowing repetitions, of maximum level $k$,
and coefficients $c_i/b$ with $c_i\in\mathbb Z$ and $b\ge1$.
If the letter sets are $S_n^i$, use the output sets
\[
 B_n=\left\{b^{-1}\sum_{i=1}^d c_i t_i:t_i\in S_n^i\right\}
      \subseteq G_n
\]
for $n\ge\max\{k,b,d\}$ and empty sets earlier. Here $b_n>b$,
and $|B_n|\le w_{n,k}^d<w_{n,k+1}$. These sets are fixed for the
whole tuple of boxes and coefficients. If
$b\pi z=\sum_i c_i\pi x_i$ with $x_i$ in the chosen boxes, then
$z_n\in B_n$ eventually. Only the starting index depends on the
representatives, since equality modulo $H$ allows finitely many
exceptions. The resulting boxes of level $k+1$ form a countable cover
together with $H$.
\end{proof}

In fact every compact subset $K$ of $S$ is countable. The identity
on $K$ is a continuous bijection from a compact space to an ordinary
Hausdorff subspace of $T$, hence a homeomorphism. Take a countable
dense subset $A$ of $K$. Then $K\subseteq J_A$ by closedness.
The rational span of $\pi(A)$ is countable and every fibre of
$\pi$ is countable. Thus $K$ is Haar-null and has ordinary open
neighbourhoods of arbitrarily small $m$-value.

\subsection{An estimate on one finite block}

We will condition on a few bits of a single block. All prefixes
leading to this block must use the same exceptional set.

\begin{lemma}\label{finite}
Let the bits indexed by a finite set $G$ be independent, each
with probability $a\in(0,1)$ of being one. For $J\subseteq G$ let
$C_J$ be the event that all bits in $J$ are one. Given real
functions $h_1,\ldots,h_d$ of the block, an integer $r\ge1$ and
$\delta>0$, there is a set $M\subseteq G$ with
\[
 |M|\le r(a^{-r}-1)\delta^{-2}
           \sum_{i=1}^d\operatorname{Var}(h_i)
\]
such that, simultaneously for $1\le i\le d$ and $|J|\le r$,
\[
 \bigl|\mathbb E[h_i\mid C_J]-
        \mathbb E[h_i\mid C_{J\cap M}]\bigr|\le\delta .
\]
\end{lemma}
\begin{proof}
Put $Z_J=a^{-|J|}1_{C_J}$. Independence gives
$\langle Z_J,Z_L\rangle=a^{-|J\cap L|}$.
Start with $M=\varnothing$. Whenever some pair $i,J$ violates
the estimate, record $g=Z_J-Z_{J\cap M}$ against $i$ and replace
$M$ by $M\cup J$. Each step adds at least one letter, so the
procedure stops.

For each $L\subseteq M$ before the update,
$\langle g,Z_L\rangle=0$. This includes $Z_\varnothing=1$, and
every earlier record is a difference of two such $Z_L$. Thus all
records are mutually orthogonal, with
\[
 \|g\|_2^2=a^{-|J|}-a^{-|J\cap M|}\le a^{-r}-1.
\]
Let $\mathcal G_i$ be the set of records against $i$ and put
$f_i=h_i-\mathbb E h_i$. Since $|\langle f_i,g\rangle|>\delta$
for $g\in\mathcal G_i$, Bessel's inequality gives
\[
 \frac{|\mathcal G_i|\delta^2}{a^{-r}-1}
 \le \sum_{g\in\mathcal G_i}
       \frac{|\langle f_i,g\rangle|^2}{\|g\|_2^2}
 \le \operatorname{Var}(h_i).
\]
Summing over $i$ and using $|M|\le r\sum_i|\mathcal G_i|$ proves the bound.
\end{proof}

The factor one in the bound is sharp for each $r$. Take disjoint
$r$-element sets $J_i$ and $h_i=1_{C_{J_i}}$. For $\delta=1-2a$
with $0<a<1/2$, omitting any letter of $J_i$ gives error at least
$1-a$ at $J=J_i$. Hence $|M|\ge dr$, while the bound
$dr(1-a^r)^2/(1-2a)^2$ tends to $dr$ as $a\downarrow0$.

One cannot simply take the union of sets chosen separately.
For two fair bits $X_1,X_2$ take $r=2$ and $\delta=1/4$. The empty set works
for $X_1(1-X_2)$, and $\{1\}$ works for $X_1$. Their union fails
for the first function at $J=\{1,2\}$, where the means are zero
and $1/2$.

\subsection{One exceptional set for all small sets}

Fix $0<p<1$. On $\Omega$ take the product probability $\nu$ with
all bits independent and with probability
\[
 a_n=\frac{p2^{-n-1}}{1-p2^{-n-1}}
\]
of a one in block $n$. Then $0<a_n<1$, and $a_n\ge s_n$ for all
sufficiently large $n$. Moreover
\begin{equation}\label{tel}
 1-a_n=\frac{1-p2^{-n}}{1-p2^{-n-1}},\qquad
                  \prod_{n\ge0}(1-a_n)=1-p .
\end{equation}
Each $y\in\Omega$ determines an ordinary closed set
\[
 R_y=\{x\in T:y_n(x_n)=0\text{ for all }n\ge0\}.
\]
Thus for each fixed $x$ the probability of $x\notin R_y$ is $p$.
For example, at $p=1/2$ the probabilities $a_n$ are
$1/3,1/7,1/15,\ldots$ and the probability of $y_n(x_n)=0$
for all $n<N$ is $2^N/(2^{N+1}-1)$.

Write $C(u)$ for the cylinder of a finite prefix $u$ of blocks,
including $C(\varnothing)=\Omega$. Each cylinder has positive
measure since $0<a_n<1$.

\begin{lemma}\label{avoid}
For every compact $B\subseteq\Omega$ of positive $\nu$-measure
there is an $E\in\mathcal I$ with the following property.
For every $A\in\mathcal I$ and every prefix $u$ with
$\nu(B\cap C(u))>0$,
there exists $y\in B\cap C(u)$ such that for each $x\in A\setminus E$
we have $y_n(x_n)=1$ for infinitely many $n$. In particular,
$R_y\cap A\subseteq E$.
\end{lemma}
\begin{proof}
Put $q(u)=\nu(B\mid C(u))$ and let $\nu_n$ be the law of block $n$.
For each prefix $u$ of length $n$ put $h_u(v)=q(uv)$
for $v\in\{0,1\}^{G_n}$. Independence of
the blocks and the partition of $C(u)$ into its child cylinders give
\[
                 \mathbb E_{\nu_n} h_u=q(u).
\]
Since $0\le h_u\le1$, its variance is at most $1/4$.

Choose $N$ with $\rho_N\le p$. For $n\ge N$ we
have $a_n\ge p\rho_n\ge s_n$. For each such $n$ and each $k\le n$,
apply Lemma~\ref{finite} once to all $d_n$ functions $h_u$ with
$r=r_{n,k}$ and $\delta=\delta_{n,k}$. The same $M_{n,k}$
works for every prefix of length $n$, with
\[
 |M_{n,k}|\le d_n r_{n,k}(a_n^{-r_{n,k}}-1)/(4\delta_{n,k}^2)
               <w_{n,k+1}
\]
by \eqref{width}. Put $M_{n,k}=\varnothing$ for $n<\max(N,k)$ and set
\[
 E=\bigcup_{k\ge0}\{x\in T:x_n\in M_{n,k}
                       \text{ for all sufficiently large }n\}.
\]
These are boxes of level $k+1$. Thus $E\in\mathcal I$ is fixed
before $A$ and the prescribed prefix are given.

Cover $A$ by boxes with letters $S_n^k$, one box at each level $k$.
Fix $n\ge N$. Put $T_i=S_n^i\setminus M_{n,i}$ for $i\le n$ and
$P_n=\bigcup_{i\le n}T_i$. Starting with $J_n=P_n$, set
$J_{k-1}=J_k\cap M_{n,k}$ for $k=n,\ldots,0$. Since
$T_k\cap M_{n,k}=\varnothing$, we have
\[
 J_k\subseteq\bigcup_{i\le k}T_i
 \quad\Longrightarrow\quad
 J_{k-1}\subseteq\bigcup_{i<k}T_i .
\]
Thus $|J_k|\le r_{n,k}$ for $0\le k\le n$ and $J_{-1}=\varnothing$, even if the
$T_i$ overlap. Each conditioning event has probability
$a_n^{|J_k|}>0$. Telescoping the estimates of Lemma~\ref{finite}
gives, for every length-$n$ prefix $u$,
\[
 \bigl|\mathbb E_{\nu_n}[h_u\mid C_{P_n}]-q(u)\bigr|
 \le \sum_{k=0}^n\delta_{n,k}
 =\tfrac12\eta_n(1-2^{-n-1})<\tfrac12\eta_n .
\]
If $q(u)\ge\rho_n$, the conditional mean exceeds $\rho_{n+1}$.
Some $v\in C_{P_n}$ therefore satisfies $q(uv)>\rho_{n+1}$.

Now start with any prescribed prefix $u$ with $q(u)>0$.
Choose $m\ge\max(N,|u|)$ with $\rho_m\le q(u)$. By averaging,
$u$ has an extension of length $m$ with conditional probability
at least $q(u)$. From block $m$ onwards use the preceding step.
Each prefix cylinder of the resulting $y$ meets $B$,
so $y\in B$ by closedness. For each $x\in A\setminus E$ some fixed $k$ satisfies
$x_n\in S_n^k$ eventually and $x_n\notin M_{n,k}$ infinitely often.
Hence $x_n\in P_n$ infinitely often after stage $m$, as required.
\end{proof}

\section{A valuation on the full open sets}\label{extensions}

Use $S,m$ from Proposition~\ref{outer} and $X,Y,W,\mu$ from
Section~\ref{prelim}. We give the construction for a family
of sets $F_z$ to be omitted whose membership relation is closed. We shall use it first for $R_y$ and
then for subsets of $R_y$ of prescribed Haar measure.

Let $\Xi$ be a compact metric space with a countable clopen base
and Borel probability $\kappa$. Let $q:\Xi\to\Omega$ be continuous
with $q_*\kappa\ll\nu$, meaning that every $\nu$-null Borel
set is $q_*\kappa$-null. Suppose that
$\{(z,x):x\in F_z\}$ is closed in $\Xi\times T$ for the ordinary
topology on $T$, and $F_z\subseteq R_{q(z)}$. For $A\in\mathcal I$ put
\[
 g_A(z)=T\setminus(J_A\cap F_z),\qquad
 \Psi(U)=\bigcap_{A\in\mathcal I}g_A^{-1}(U)
                         \quad(U\in\sigma(Y)).
\]
By Lemma~\ref{span}, $g_A(z)$ is $\tau$-open and has value one.
The maps $g_A$ decrease pointwise as $A$ increases.

\begin{lemma}\label{stability}
Each $g_A:\Xi\to\Sigma Y$ is continuous. For each Scott open $U$
there is an $A_0\in\mathcal I$ such that $\Psi(U)=g_A^{-1}(U)$
whenever $A\in\mathcal I$ contains $A_0$. The rule
$v(U)=\kappa(\Psi(U))$ is a continuous probability valuation with
\[
                    v(E_x)=\kappa\{z:x\notin F_z\}.
\]
It has a Borel probability extension agreeing on any prescribed
countable family of Borel sets with some $(g_A)_*\kappa$.
On opens each of these pushforwards is central and dominates $v$.
\end{lemma}
\begin{proof}
\emph{Continuous approximations.}
Fix a countable clopen base. Let $C_n(z)$ be the cell of $z$ in
the finite partition generated by the first $n$ basic sets. Put
\[
 F_{z,n}=\bigcup_{z'\in C_n(z)}F_{z'},\qquad
 g_{A,n}(z)=T\setminus(J_A\cap F_{z,n}).
\]
Each $F_{z,n}$ is compact in the ordinary topology by projection
of a closed subset of $C_n(z)\times T$. The sets decrease to $F_z$.
Indeed, for a point in every $F_{z,n}$ the nested compact sets
of possible $z'$ have a common member, necessarily $z$.
The maps $g_{A,n}$ are locally constant with values in $Y$ and
increase pointwise to $g_A$. For a Scott open $U$,
$g_A^{-1}(U)=\bigcup_n g_{A,n}^{-1}(U)$, proving continuity.
Their laws are finite sums of point valuations and increase on
opens to $(g_A)_*\kappa$. Each finite sum commutes by additivity.
In either order, the dyadic formula of Lemma~\ref{integration}
passes this equality to the increasing limit.

\emph{Stabilization.} Write $O_A=g_A^{-1}(U)$. For each basic set $C$ for which $C\not\subseteq O_A$
for some $A$, choose one such index $A_C$. Their countable union
$A_0$ belongs to $\mathcal I$. Every basic set in $O_{A_0}$ lies
in every $O_A$, since otherwise
$C\subseteq O_{A_0}\subseteq O_{A_C}$ contradicts the choice.
Thus $O_{A_0}=\Psi(U)$, and this equality persists for larger indices.

For $B$ Borel in $\Sigma Y$, consider $g_A^{-1}(B)$ as $A$
increases in $(\mathcal I,\subseteq)$. The Borel sets with eventually
constant inverse image form a $\sigma$-algebra, since countably many indices have a common upper
bound. They include the opens. The eventual inverse image preserves
complements and countable unions. Taking its $\kappa$-measure
gives a Borel probability extending $v$. In particular $v$ is
strict, normalized, monotone and modular. A common upper bound for
the stabilizing indices gives the asserted agreement. On opens
domination follows from the intersection defining $\Psi$.
Also $\Psi(E_x)=\{z:x\notin F_z\}$, since $x\in J_{\{x\}}$.

\emph{Arbitrary directed unions.}
Stabilization alone only handles countably many simultaneous tests.
Let $U=\bigcup_i U_i$ be an arbitrary union of Scott opens.
Both $\Psi(U)$ and $\bigcup_i\Psi(U_i)$ are open in $\Xi$ by
stabilization, and the latter is contained in the former.
If the Borel difference $\Psi(U)\setminus\bigcup_i\Psi(U_i)$
has positive measure, it contains a compact set $B$ of positive
measure. Indeed, take a basic clopen subset of $\Psi(U)$ meeting
the difference in positive measure and remove $\bigcup_i\Psi(U_i)$.

For every basic $C$ with $\kappa(B\cap C)>0$, the set $q(B\cap C)$
is compact and has positive $\nu$-measure by absolute continuity.
Let $E\in\mathcal I$ be the union of the exceptional sets from
Lemma~\ref{avoid} for all these images. The base is countable,
so this single $E$ works before we choose an index $i$ or a
stabilizing set for $U_i$. The opens $g_E^{-1}(U_i)$
cover $B$ since $B\subseteq\Psi(U)$. By the countable base there
are $j,C$ with
\[
       C\subseteq g_E^{-1}(U_j),\qquad \kappa(B\cap C)>0.
\]
Choose $A\in\mathcal I$ containing $E$ and a stabilizing index
for $U_j$. Apply Lemma~\ref{avoid} to $J_A$ on $q(B\cap C)$ with
the empty prefix. The exceptional set for $q(B\cap C)$ is contained in $E$.
For the resulting $y$ take $z\in B\cap C$ with $q(z)=y$. Then
\[
        F_z\cap J_A\subseteq R_y\cap J_A\subseteq E
                     \subseteq J_E\subseteq J_A .
\]
Hence $g_A(z)=g_E(z)\in U_j$, contradicting
$z\notin\Psi(U_j)=g_A^{-1}(U_j)$.

Thus $\Psi(U)$ and $\bigcup_i\Psi(U_i)$ agree up to a null set
that may depend on the family. For directed families, take a
countable subcover of the latter union. Each finite subunion is
contained in a single $\Psi(U_i)$, so $v(U)=\sup_i v(U_i)$.
No common exceptional null set for all directed families is used.
\end{proof}

\paragraph{Pointwise preservation of unions}
For fixed $z$, the rule $U\mapsto 1_{\Psi(U)}(z)$ preserves directed
unions exactly when $F_z\in\mathcal I$. In that case it is evaluation
at $g_{F_z}(z)=T\setminus F_z$, the least of the $g_A(z)$.
Otherwise let $D$ run through the finite subsets of $F_z$ and put
$U_D=\bigcup_{x\in D} E_x$. Each $g_A(z)$ meets $F_z$ since
$J_A\in\mathcal I$. Hence $z\in\Psi(\bigcup_D U_D)$, but
$z\notin\Psi(U_D)$ for every $D$, as $g_D(z)$ misses $D$.

\subsection{The negative answer to the Jones--Plotkin problem}\label{jpstep}

\begin{proof}[Proof of the first assertion of Theorem~\ref{main}]
Take $(\Xi,\kappa)=(\Omega,\nu)$, $q$ the identity and $F_y=R_y$.
The relation is closed since each block test is clopen.
The resulting valuation $\alpha$ extends to a Borel probability
and satisfies $\alpha(E_x)=p$ by \eqref{tel}. Lemma~\ref{eval}
gives, with the order of the variables as in \eqref{orders},
\[
 \begin{aligned}
 L(W)&=\int_X\alpha(D)\,d\mu(D)
      =\int_S\alpha(E_x)\,dm(x)=p,\\
 R(W)&=\int_Y\mu(W^V)\,d\alpha(V)
      =\int_Y m(V)\,d\alpha(V)=1 .
 \end{aligned}
\]
This already separates the two Jones--Plotkin pairings.

For $\mu$, give $T$ its ordinary compact metric topology and put
$r(x)=T\setminus\{x\}\in Y$. The map $r:T\to\Sigma Y$ is continuous.
Indeed, if $x_i\to x$, the sets $K_j=\{x\}\cup\{x_i:i\ge j\}$ are
ordinary countable compact sets, hence closed and Haar-null.
Their complements belong to $Y$ and increase to $r(x)$. Every Scott
open containing $r(x)$ thus contains some $T\setminus K_j$ and
therefore contains $r(x_i)$ for all $i\ge j$.

By compactness of $r(T)$ in $\Sigma Y$ the set
$\mathcal H=\{D\in X:r(T)\subseteq D\}$ is Scott open. It contains
no $E_x$, as $r(x)\notin E_x$. Hence $\mu(\mathcal H)=0$.
Choose $U_i\in Y$ with empty intersection as in
Proposition~\ref{noextension}. If $D$ contains every $U_i$, then
for each $x$ some $U_i$ is contained in $r(x)$, so $r(x)\in D$.
Consequently $\bigcap_i W^{U_i}\subseteq\mathcal H$.
A Borel probability extending $\mu$ would assign value one to the
intersection and zero to $\mathcal H$.
\end{proof}

\begin{proof}[Proof of Theorem~\ref{range}(i)]
Let $Y_\bot=Y\cup\{\varnothing\}$, ordered by inclusion. This is
a topology on $T$. Every union with a member of $Y$ has value one,
and finite intersections of members of $Y$ have value one by
modularity. Both $X$ and $Y_\bot$ are therefore spatial frames.
So is $P_0=X\times Y_\bot$, since products of open-set lattices
are open-set lattices of topological disjoint sums. As a dcpo,
$Y_\bot$ always carries its Scott topology.

Regard each $\alpha_q$ as a valuation on $Y_\bot$ by inclusion.
Extend $W$ to $X\times Y_\bot$ by making it false at the new bottom.
This is Scott open since a directed family with nonbottom second
supremum has a cofinal part with nonbottom second coordinate.
Independently of $p$, define
\[
       A_0=\{((D,V),(D',V')):V'\in D\}.
\]
It is the inverse image of the extended $W$ under a projection
onto two coordinates.

Choose $0<q<p$ and put
\[
 a=\sqrt{\frac{1-p}{1-q}},\qquad
 \xi=a\mu+(1-a)\delta_Y,\qquad
 \zeta=a\alpha_q+(1-a)\delta_T .
\]
Define the iterated law on $P_0$ by
\[
        \theta_p(C)=\int_X\zeta(C_D)\,d\xi(D)
        \qquad(C\in\sigma(P_0)).
\]
Its marginals are $\xi,\zeta$.
It has mass at least $(1-a)^2$ on every nonempty Scott open,
since each contains the top $(Y,T)$.
For two copies of $\theta_p$, $A_0$ uses just the first marginal
of the first copy and the second marginal of the second copy.
For $\mu,\alpha_q$ the two values are $q,1$. Each of the other
three terms in the mixture gives $1$ in both orders, since
$\alpha_q(Y)=1$ and $T\in E_x$ for every $x$. Thus
\[
               L(A_0)=a^2q+1-a^2=p,\qquad R(A_0)=1 .\qedhere
\]
\end{proof}

\paragraph{The product topology at the evaluation relation}
We show that $W$ has empty interior in $\Sigma X\times\Sigma Y$
and that
\begin{equation}\label{nonborel}
    W\in\sigma(X\times Y),\qquad
    W\notin\mathcal B(\Sigma X\times\Sigma Y),
\end{equation}
where $\mathcal B$ denotes the Borel $\sigma$-algebra of the
indicated topological space. This concerns the measurability of
a subset of a product, separately from the question of extending
either marginal valuation to a measure.

To prove both assertions, we show that no countable intersection
of nonempty product-open sets is contained in $W$. Each such open
contains the top $(Y,T)$, so it suffices to use rectangles
$\mathcal D_i\times U_i$ about this point. Work with the
construction of $\alpha_p$, in which $F_y=R_y$. Take a common
stabilizing index $A_*\in\mathcal I$ for the $U_i$ in
Lemma~\ref{stability}. Cover $J_{A_*}$ by boxes with letters
$S_n^k$, one at each level $k$, and choose the bit pattern $y$
by putting ones in block $n$ exactly on $\bigcup_{k\le n} S_n^k$.
Each $x\in J_{A_*}$ eventually has $y_n(x_n)=1$, and
\[
 R_y\cap J_{A_*}=\varnothing,\qquad
 \lambda(R_y)\ge 1-\sum_{n\ge0}r_{n,n}/b_n\ge\tfrac12
\]
by \eqref{width} and the choice of $b_n$. Hence $g_{A_*}(y)=T$
belongs to every $U_i$. Stabilization gives
$y\in\bigcap_i\Psi(U_i)$, so $g_A(y)\in U_i$ for every $i$
and every $A\in\mathcal I$.

Every $V\in Y$ meets the ordinary closed set $R_y$, since
$m(V)=1$. Otherwise $V$ would be covered by the ordinary open
$T\setminus R_y$ of measure at most $1/2$. Thus
$\bigcup_{x\in R_y}E_x=Y\in\mathcal D_i$.
For each $i$, choose a finite $A_i\subseteq R_y$ with
$\bigcup_{x\in A_i}E_x\in\mathcal D_i$ by Scott openness.
Set $A=\bigcup_i A_i\in\mathcal I$ and $D=\bigcup_{x\in A}E_x$.
Then $(D,g_A(y))$ is in every rectangle, but $g_A(y)$ misses
$A$ and hence is not in $D$. This proves the assertion.

Every Borel set belongs to the $\sigma$-algebra generated by
some countable list of opens, since sets with this property form
a $\sigma$-algebra. If $W$ were product-Borel, remove the empty
sets from such a list. Every point of the intersection would have
the same membership in all generating opens as the top, hence
would belong to $W$. This contradicts the preceding assertion
and proves \eqref{nonborel}. In particular the only product-open
subset of $W$ is empty. Every product-open superset has value one
in both orders for $\mu,\alpha_p$, by $R(W)=1$ and agreement on
product opens.

The open $A_0$ is likewise not product-Borel on $P_0^2$. The map
$(D,V)\mapsto((D,T),(Y,V))$ is continuous for the two product
topologies and pulls $A_0$ back to $W$. Consequently
$\sigma(P_0)\times\sigma(P_0)\subsetneq\sigma(P_0^2)$,
so $P_0\notin\mathbf E$ and $P_0\notin\mathbf R$.
In particular $P_0$ cannot satisfy both hypotheses of the
countable testing criterion of Ji and Xu \cite[Theorem~2.1]{jixu},
since that theorem would then apply to its square.

\subsection{The range below one probability valuation}

Write $r=1-p$. For the preceding construction a given $x$ belongs
to $R_y$ with probability $r$, but the Haar measure of $R_y$ varies
with $y$. We now arrange that both quantities are $r$.

\begin{proof}[Proof of the second assertion of Theorem~\ref{main}]
Let $Z_n(y)$ be the set of zero letters of block $n$, and let
$z_n(y)=1-|Z_n(y)|/b_n$ be the proportion of ones.
By geometric decay choose $\ell$ with $\sum_{n\ge\ell}\sqrt{a_n}<p$.
Let $K$ be the compact set on which $z_n=0$ for $n<\ell$ and
$z_n\le\sqrt{a_n}$ for $n\ge\ell$. Its first $\ell$ constraints have
positive probability. Independently of these, the probability that
some later constraint fails is at most $\sum_{n\ge\ell}\sqrt{a_n}$,
since $\mathbb E z_n=a_n$. Thus $\nu(K)>0$. On $K$ the product below converges uniformly,
so $d$ is continuous.
\[
 d(y)=\lambda(R_y)=\prod_n(1-z_n(y))
        \ge 1-\sum_{n\ge\ell}\sqrt{a_n}>r .
\]

We first cut out a compact subset $Q_y$ of $R_y$ of measure $r$.
Of the $D_N=\prod_{i<N}b_i$ cylinders of length $N$, precisely
$M_N(y)=\prod_{i<N}|Z_i(y)|$ meet $R_y$. Order these cylinders
lexicographically using the standard residues, starting at rank zero.
Let $Q_{y,N}$ be the union of the listed cylinders of ranks $j$ with
\[
                         j\,d(y)\le r M_N(y).
\]
This is a closed relation in $(y,x)$, since the list depends only
on the first $N$ blocks and $d$ is continuous. The weak inequality
keeps the relation closed even when $rM_N(y)/d(y)$ is an integer. Each listed cylinder
has $|Z_N(y)|$ consecutive children in the next list. A parent
of rank $j$ has first child of rank $j|Z_N(y)|$, so the $Q_{y,N}$
decrease with $N$. Write
$c_N(y)=M_N(y)/D_N$ and $\epsilon_N=\sum_{i\ge N}\sqrt{a_i}$.
As $r<d(y)$, counting from zero gives
\[
 r\le\lambda(Q_{y,N})
  =\frac{\lfloor r M_N(y)/d(y)\rfloor+1}{D_N}
  \le \frac{r c_N(y)}{d(y)}+\frac1{D_N}
  \le r+\epsilon_N+\frac1{D_N},
\]
since $0\le c_N(y)-d(y)\le\sum_{i\ge N}z_i(y)\le\epsilon_N$.
Thus $Q_y=\bigcap_N Q_{y,N}\subseteq R_y$ has measure $r$.

Take $\Xi=K\times T$ with $\kappa=\nu(\,\cdot\mid K)\otimes\lambda$.
For $z=(y,u)$ put
\[
 F_z=u+Q_y,\qquad q(z)_n(a)=y_n(a-u_n)\quad(a\in G_n).
\]
The relation $x\in F_z$ is closed, $q$ is continuous and
$F_z\subseteq u+R_y=R_{q(z)}$. For fixed $u$, the permutations of
the letters preserve both $K$ and the block law. Hence
$q_*\kappa=\nu(\,\cdot\mid K)\ll\nu$. We have
\[
     \lambda(F_z)=r\quad(z\in\Xi),\qquad
     \kappa\{z:x\in F_z\}=r\quad(x\in T).
\]
Translation invariance gives the first identity. For the second,
replace $F_z$ by $u+Q_{y,N}$. For fixed $x$ the
prefixes of $x-u$ run through all $D_N$ possibilities with equal
probabilities. Summing over them gives the conditional mean of
$\lambda(Q_{y,N})$ under $\nu(\,\cdot\mid K)$. This tends to $r$
by the uniform bounds above, and the events decrease.

Lemma~\ref{stability} gives a valuation $\beta$ satisfying (ii)
with $\beta(E_x)=p$ for all $x$. Here every $F_z$ has positive
measure, so the pointwise failure above occurs at every $z$.

\emph{The upper bound.}
Fix $\theta\le\beta$, put $t=\theta(Y)$ and $h(x)=\theta(E_x)$.
The second integral is $t$, and the first is $\int_S h\,dm$ by
change of variables. The function $h$ is lower semicontinuous on
$S$ by Lemma~\ref{eval}. We do not assume that $h$ is ordinary
Borel measurable.
From each ordinary cylinder $C$ of length $N\ge1$ choose
$x_C\in C$ with $h(x_C)>\sup_C h-1/N$. Put
\[
 H_N(V)=D_N^{-1}\sum_C1_{E_{x_C}}(V),\qquad
 U_N(z)=D_N^{-1}\sum_C1_{F_z}(x_C).
\]
Since the cylinders have $m$-value $1/D_N$, the step function
formed from the cylinder suprema gives
\[
 \int_S h\,dm\le N^{-1}+\int_Y H_N\,d\theta
 \le N^{-1}+pt+\int_Y(H_N-p)_+\,d\beta .
\]
Indeed $H_N\le p+(H_N-p)_+$, and the positive part is lower
semicontinuous, so domination on opens suffices. Each strict upper level set of $H_N$
is a finite union of finite intersections of the $E_{x_C}$.
Since the eventual inverse image preserves these operations,
applying $\Psi$ gives
\[
 \int_Y(H_N-p)_+\,d\beta
   =\mathbb E_\kappa(r-U_N)_+
   =\mathbb E_\kappa(U_N-r)_+ .
\]
Here $\mathbb E_\kappa U_N=r$ by the fixed probability of omission.
For each $z=(y,u)$ the set $u+Q_{y,N}$ covers $F_z$ and is a
union of length-$N$ cylinders, each with exactly one representative.
Thus $U_N(z)\le\lambda(Q_{y,N})\le r+\epsilon_N+1/D_N$.
The last expectation tends to zero, giving $\int_S h\,dm\le pt$.

\emph{Attainment.}
If $t>0$, some $\theta(E_x)>0$, since the $E_x$ cover $Y$ and
finite unions of null opens are null. Every nonempty open
has positive $m$-value by $O\subseteq O^*$ and \eqref{star}.
Thus $\int_S h\,dm>0$.

For $0<t\le1$ take $\theta=t\beta$ to attain $pt$.
For $0<c<1$ use the valuation $\alpha_c$ from the first assertion
with $\alpha_c(E_x)=c$. The intersection map $Y\times Y\to Y$
is well defined by modularity and preserves directed suprema.
Push the iterated law with $\beta$ outermost and $\alpha_c$
innermost through this map and multiply by $t$. The resulting
valuation $\theta$ is below $t\beta$ since $V\cap V'\subseteq V$,
and $\theta(E_x)=tpc$ for every $x$. This proves (i).
\end{proof}

If $\beta-\theta$ is also a continuous valuation, applying the
bound to both summands forces the pair for $\theta$ to be $(pt,t)$.
Thus requiring an additive component in place of domination on opens
reduces the range to the line segment.

On the set of continuous probability valuations on $Y$, centrality
is not measurable for the $\sigma$-algebra generated by the maps
$v\mapsto v(U)$, $U\in\sigma(Y)$. Every measurable set is
determined by countably many evaluations, since sets with this property
form a $\sigma$-algebra. By (i), $\beta$ is noncentral, yet by
(ii) on any such list of evaluations
it agrees with a central probability valuation.

\section{When do two valuations commute?}\label{recovery}

We return to $\xi,\zeta$ on $P,Q$ and to the notation of
\eqref{orders}. We first give a test on the original spaces, then
a test involving only sets of full value.

\subsection{A local test on sections}

For opens $V\subseteq U$ in $P$ put $C=U\setminus V$ and
$\xi(C)=\xi(U)-\xi(V)$. When $\xi(C)>0$ define
\[
 \xi_C(G)=\frac{\xi(G\cap U)-\xi(G\cap V)}{\xi(C)}
                  \qquad(G\in\sigma(P)).
\]
These differences depend only on $C$. Indeed, if $C\subseteq U'$
with $U'$ open, intersecting $U,V$ with $U'$ leaves the difference
unchanged by modularity, since $U=V\cup(U\cap U')$.
One may thus intersect the two upper opens of any two presentations.
For $G\subseteq G'$ the increase on $U$ is at least the increase
on $V$, since
\[
 \xi(G\cap V)+\xi(G'\cap U)
     \ge \xi(G\cap U)+\xi(G'\cap V)
\]
by modularity applied to $G\cap U$ and $G'\cap V$.
Thus $\xi_C$ is monotone. Modularity follows by subtraction,
and directed continuity follows by taking limits in the two terms.
Together with normalization this gives a continuous probability
valuation.

For a positive difference $D$ of opens in $Q$ define $\zeta_D$
in the same way. Write $L_{C,D},R_{C,D}$ for the two orders
computed with $\xi_C,\zeta_D$. For nested opens $B\subseteq G$
in $Q$ we have
\begin{equation}\label{loss}
 \zeta(D)\bigl(\zeta_D(G)-\zeta_D(B)\bigr)\le\zeta(G)-\zeta(B).
\end{equation}
Indeed, if $D=U'\setminus V'$, the function
$G\mapsto\zeta(G)-\zeta(G\cap U')+\zeta(G\cap V')$ is monotone
by modularity. Hence $\zeta(D)\zeta_D$ is an \emph{additive component}
of $\zeta$, meaning that the remainder is a continuous valuation.
More generally, a continuous valuation $\lambda$ is a component of
$\xi$ precisely when
\[
       \lambda(U)-\lambda(V)\le \xi(U)-\xi(V)
               \qquad(V\subseteq U\text{ open}).
\]
This says that $\xi-\lambda$ is monotone. Modularity and directed
continuity of the difference follow by subtraction, since the
values are finite.

\begin{theorem}\label{local}
Fix a Scott open $A\subseteq P\times Q$. The following conditions
are equivalent.
\begin{enumerate}
\item[(i)] $L_{C,D}(A)\le R_{C,D}(A)$ for all differences of opens
$C,D$ of positive $\xi$- and $\zeta$-value, respectively.
\item[(ii)] For every $x\in P$, every such $C$ and $0<\varepsilon<1$,
with $B=\{y\in A_x:\xi_C(A^y)>1-\varepsilon\}$,
\begin{equation}\label{sharp}
 \varepsilon\bigl(\zeta(A_x)-\zeta(B)\bigr)
 \le \zeta(A_x)-\int_P\zeta(A_z\cap A_x)\,d\xi_C(z).
\end{equation}
\item[(iii)] For every $x\in P$ and every $0<\varepsilon<1$,
there is a Scott open neighbourhood $N$ of $x$ such that every
difference of opens $C\subseteq N$ of positive $\xi$-value satisfies
\begin{equation}\label{localtest}
 \zeta\{y\in A_x:\xi_C(A^y)>1-\varepsilon\}
             \ge \zeta(A_x)-\varepsilon .
\end{equation}
\end{enumerate}
In (i) it suffices to test $D=A_x$ for $x\in P$ with $\zeta(A_x)>0$.
Equivalently, one may require the inequality for every pair of
nonzero additive components of $\xi,\zeta$, each normalized to
mass one.
The inequality $L\le R$ holds on all Scott opens if and only if
\textup{(iii)} holds for every $A$.
\end{theorem}
\begin{proof}
Assume (i) only for the indicated sections $D=A_x$.
If $\zeta(A_x)=0$, both sides of \eqref{sharp} vanish. Otherwise
multiplication by $\zeta(A_x)$ gives
\[
 \int_P\zeta(A_z\cap A_x)\,d\xi_C(z)
 \le \int_Q 1_{A_x}(y)\xi_C(A^y)\,d\zeta(y)
 \le (1-\varepsilon)\zeta(A_x)+\varepsilon\zeta(B).
\]
The last estimate splits the layer integral at $1-\varepsilon$.
This proves (ii). For (iii) take
\[
 N=\{z:\zeta(A_z\cap A_x)>\zeta(A_x)-\varepsilon^2\}.
\]
This is a Scott open neighbourhood of $x$. If $C\subseteq N$,
then $\xi_C(N)=1$, so \eqref{sharp} gives \eqref{localtest}.

Assume (iii) and let $\lambda,\rho$ be nonzero additive components
of $\xi,\zeta$, respectively, before normalization. Fix
$0<\varepsilon<1$ and choose $N_x$ as in (iii) for each $x$.
Write $g(x)=\rho(A_x)$. List any nonempty finite set of points
$x_1,\ldots,x_n$ in order of nonincreasing $g(x_i)$ and put
\[
 U_0=\varnothing,\qquad U_i=\bigcup_{j\le i}N_{x_j},
 \qquad C_i=U_i\setminus U_{i-1}.
\]
When $\xi(C_i)>0$, let
$B_i=\{y\in A_{x_i}:\xi_{C_i}(A^y)>1-\varepsilon\}$.
Otherwise put $B_i=A_{x_i}$. Component masses on differences of
opens are bounded by the original masses. Thus \eqref{localtest}
gives $\rho(B_i)\ge g(x_i)-\varepsilon$, and for $y\in B_i$,
\[
 \lambda(C_i\setminus A^y)\le\xi(C_i\setminus A^y)
                      \le\varepsilon\xi(C_i).
\]
Indeed,
$C_i\setminus A^y=U_i\setminus(U_{i-1}\cup(U_i\cap A^y))$,
a difference of nested opens. If $\xi(C_i)>0$, its $\xi$-value
is $\xi(C_i)(1-\xi_{C_i}(A^y))$. When $\xi(C_i)=0$ the claim
follows from the component bound alone.
Since $\sum_i\lambda(C_i\cap A^y)=\lambda(U_n\cap A^y)$, we get
\[
 \lambda(A^y)+\varepsilon\ge\sum_i\lambda(C_i)1_{B_i}(y).
\]
Integrating with respect to $\rho$ and using that both masses
are at most one gives
\[
 \int_Q\lambda(A^y)\,d\rho(y)+2\varepsilon
 \ge\sum_i\lambda(C_i)g(x_i)
 =\int_P\max_i\bigl(g(x_i)1_{N_{x_i}}\bigr)\,d\lambda .
\]
For the equality, the maximum takes the value $g(x_i)$ on $C_i$
because the list is in nonincreasing order. Its strict upper level
sets are the corresponding $U_i$. As the finite set increases,
the maxima have directed supremum at least $g$, since $x\in N_x$.
Lemma~\ref{integration} and $\varepsilon\downarrow0$ now give
the comparison for $\lambda,\rho$. Normalizing proves the component
assertion, which includes (i) by \eqref{loss}.

Finally suppose $L\le R$ on all opens. For $C=U\setminus V$ as
above and any Scott open $A$, put
\[
              A'=(V\times Q)\cup\bigl(A\cap(U\times Q)\bigr).
\]
Then
\[
 L(A')=\xi(V)+\xi(C)L_{C,Q}(A),\qquad
 R(A')=\xi(V)+\xi(C)R_{C,Q}(A).
\]
Indeed, $\xi(V\cup(U\cap G))=\xi(V)+\xi(C)\xi_C(G)$ by modularity.
For the first identity take $G=\{z:\zeta(A_z)>t\}$ at each level
$0\le t<1$. For the second take $G=A^y$ and integrate in $y$.
Thus the inequality persists on all opens after restricting $\xi$.
The same argument in the second coordinate gives (i) for every
$A$. The converse takes $C=P$ and $D=Q$.
\end{proof}

Two related results help explain the proof. The function
$r(U)=R(A\cap(U\times Q))$ is a finite continuous valuation,
so $r(C)$ is defined by differences of nested opens. Write
$h(x)=\zeta(A_x)$. For dyadic $t\ge0$ and $h(x)>t$, choose
$2\varepsilon<h(x)-t$ in (iii). On each difference $C$ inside
the resulting neighbourhood, integration over the open in
\eqref{localtest} gives
\[
 r(C)\ge (1-\varepsilon)(h(x)-\varepsilon)\xi(C)
       \ge t\xi(C).
\]
For $C\subseteq\{h>t\}$, intersect $C$ with a finite union of
these neighbourhoods and partition the intersection by successive
differences as above. Passing to the directed union gives the
same bound on $C$. This is the local domination condition in
Goubault-Larrecq \cite[Lemma~21]{rn} for $r(P)\ge\int h\,d\xi$.

Another route to the component assertion is Fefferman's partition
theorem \cite[Theorem~2]{fef}. On the algebra generated by the
opens the component $\lambda$ is bounded by $\xi$. Indeed any
finite family of opens gives a partition into differences of
nested opens, and modularity makes the assigned masses consistent
under refinement. Thus $\lambda/\lambda(P)$ is absolutely
continuous in the required uniform sense, with bound
$\xi(E)/\lambda(P)$ on every algebra set $E$. The resulting
partition approximations are mixtures of normalized restrictions
after refinement into differences of opens. The finite-sum argument
in the proof treats both components directly.

Applying the global assertion in both directions shows that every
normalized nonzero additive component of a central probability
valuation is central. Domination on opens alone would not suffice.
In Theorem~\ref{main}, $\beta\le\delta_T$ since $T$ is the top
element of $Y$, but $\beta$ does not commute with $\mu$.

\paragraph{Double limits}
The double limit condition for $1_A$ requires the two iterated
limits of $1_A(x_m,y_n)$ to agree whenever both exist, for every
pair of sequences. The connection between this condition and
interchange for bounded linear functionals or finitely additive
measures was studied by Simons \cite{simons} and Sinclair
\cite{sinclair}. Here it suffices for equality in all the tests of
Theorem~\ref{local}(i). We include an argument to explain why
the original valuations need no measure extensions.

Fix any two of the normalized restrictions, denoted by $\lambda$
and $\rho$. Write $f=1_A$, $g(x)=\rho(A_x)$ and
$h(y)=\lambda(A^y)$. Choose finite probability laws $\lambda_n$
and $\rho_n$ on points, approximating the integrals of $g$ and
$h$, respectively, within $2^{-n}$. Require in addition exact
agreement on all sections at the points used by the opposite laws
in earlier stages. This is possible by partitioning each space
using the finitely many section opens and the dyadic levels of
$g$ or $h$, then placing each cell's mass at one of its points.
The masses are the differences on nested opens described above.

Let $P',Q'$ be the countable unions of these finite supports.
Take the compact metrizable closures $K,L'$ of the row and column
vectors, respectively,
\[
 (g(x),(f(x,y))_{y\in Q'})\quad(x\in P'),\qquad
 (h(y),(f(x,y))_{x\in P'})\quad(y\in Q'),
\]
in the corresponding products of $[0,1]$ and copies of $\{0,1\}$.
Push the finite laws to these spaces and take weakly convergent
subsequences, with limits $\lambda',\rho'$. Write the vectors as
$r=(r_*,(r_y))$ and $c=(c_*,(c_x))$. Integration of coordinates gives
\[
 \begin{aligned}
 \int r_y\,d\lambda'&=h(y),&
 \int c_x\,d\rho'&=g(x),\\
 \int r_*\,d\lambda'&=\int g\,d\lambda,&
 \int c_*\,d\rho'&=\int h\,d\rho .
 \end{aligned}
\]

If the rows indexed by $x_i$ tend to $r$ and the columns indexed
by $y_j$ tend to $c$, then
$c_{x_i}$ and $r_{y_j}$ have the same limit. Indeed, pass to
arbitrary convergent subsequences of the two scalar sequences.
Their limits are the two iterated limits of the corresponding
submatrix, hence equal. This defines a common value $F(r,c)$
independent of the approximating sequences. For fixed $c$, this
is the pointwise limit in $r$ of the continuous coordinates
$r_{y_j}$, and similarly in the other variable. Dominated
convergence gives $\int F(r,c)\,d\rho'(c)=r_*$ by using the
$x_i$, and $\int F(r,c)\,d\lambda'(r)=c_*$ by using the $y_j$.
For joint measurability, select for each $r$ the first row in
an enumeration within distance $1/n$ of $r$. This choice is
Borel, and the corresponding coordinate of $c$ tends to $F(r,c)$.
Ordinary Fubini on $K\times L'$ now yields
$\int g\,d\lambda=\int h\,d\rho$.

The converse for a fixed pair fails. Give $\mathbb N$ the equality
order, take geometric probabilities on both copies and consider
the event $i\le j$. All restrictions commute by summation, whereas the two
iterated limits of the indicator are zero and one.

\paragraph{Restricting one valuation}
For $W$ and the particular pair $(\mu,\beta)$ constructed in Section~\ref{extensions},
replacing either valuation alone by a normalized additive component
leaves the pair $(p,1)$ unchanged. For $\beta$ this follows by
applying Theorem~\ref{main}(i) to both summands. For $\mu$ it follows
from $\mu(W^V)=1$ and $\mu\{D:\beta(D)>s\}=1_{\{s<p\}}$, since
$\beta(E_x)=p$. Every normalized component agrees on events of
value zero or one.

Theorem~\ref{fixed} gives the range when both valuations can vary.

\paragraph{Why both restrictions matter}
Testing each side separately can give equality in every test
while Theorem~\ref{local}(i) fails. Take either iterated law of
$\mu,\beta$ and put half of it on each of two disjoint copies
of $X\times Y$. Use this valuation in both
variables. On inputs $(i,D,V)$ and $(j,D',V')$ test $V'\in D$
if $i=j$, and $V\in D'$ otherwise. This defines a Scott open
since the tags form an antichain. If one side is replaced by a
normalized component, condition on each of its positive tags.
Its projected laws are normalized components of the marginals,
since restriction to a tag and projection preserve sums.
The opposite tag is still uniform. Averaging $(p,1)$ and $(1,p)$
thus gives equality. Restricting both sides to distinct tags
gives $(1,p)$. In particular, even the identity
$R(A\cap(U\times Q))=\int_U\zeta(A_x)\,d\xi(x)$ for every open
$U\subseteq P$ does not suffice for (i).

\paragraph{Sharpness of the local test}
The coefficient in \eqref{sharp} is sharp even for two-point
antichains. Give the two points of $P$ masses $1-\varepsilon$ and
$\varepsilon$, and those of $Q$ masses $1-b$ and $b$, with $0<b<1$.
Let $A$ contain all pairs except the pair of second points.
For $C=P$ and $x$ the first point, the second column has value
exactly $1-\varepsilon$, so both sides of \eqref{sharp} equal
$\varepsilon b$.

Restricting \eqref{localtest} to open $C$ would be insufficient.
Take $P=Y$, $Q=X$ from Theorem~\ref{main}, and set
$\xi=(\alpha+\delta_T)/2$, $\zeta=\mu$. The transpose of $W$
has $L-R=(1-p)/2>0$. Yet the weakened test holds for every $A$.
Indeed choose an open neighbourhood $N$ of $x$ with
$\xi(N)<\inf_{U\ni x}\xi(U)+\varepsilon/2$, the infimum being
over open neighbourhoods. For nonempty open $C\subseteq N$ and
$y\in A_x$, modularity gives
\[
 \xi(C)-\xi(C\cap A^y)
 \le \xi(N)-\xi(N\cap A^y)<\varepsilon/2 .
\]
Since $C$ contains the top $T$, we have $\xi(C)\ge1/2$ and hence
$\xi_C(A^y)>1-\varepsilon$.

A valuation $\zeta$ is \emph{tight} \cite{gl} if for every open
$B$ and $0\le t<\zeta(B)$ there is a compact $K\subseteq B$ such
that every open containing $K$ has value greater than $t$.
One may saturate a compact witness. Requiring a finite witness
before saturation gives point-continuity.

\begin{corollary}\label{tight}
If $\zeta$ is tight then $L\le R$. Two tight continuous probability
valuations commute.
\end{corollary}
\begin{proof}
In \eqref{localtest} the case $\zeta(A_x)\le\varepsilon$ is immediate.
Otherwise take $K\subseteq A_x$ for $t=\zeta(A_x)-\varepsilon$.
The set $N=\{z:K\subseteq A_z\}$ is Scott open by compactness, since
sections preserve directed suprema. For $C\subseteq N$ of positive
value, $\xi_C(A^y)=1$ for every $y\in K$. Thus the open in
\eqref{localtest} contains $K$.
\end{proof}

In particular, the first valuation $\mu$ of Theorem~\ref{main}
cannot be tight, since tightness of that valuation would give
$R(W)\le L(W)$. Nevertheless $\mu$ commutes with every point
valuation by evaluation.

This yields another positive case of the Jones--Plotkin problem.
A space $S$ is \emph{consonant} if, whenever an open $U$ belongs
to a Scott open family $\mathcal H$ of opens, some compact
$K\subseteq U$ has all its open neighbourhoods in $\mathcal H$.
Taking $\mathcal H=\{V:v(V)>t\}$ shows that every continuous
probability valuation on such a space is tight \cite{gl}.
Consequently any pair of dcpos with consonant Scott spaces
satisfies the Fubini identity for finite continuous valuations.
In particular none of $\Sigma X,\Sigma P_0,\Sigma Z$ is consonant.
For $X$ use $\mu$ above, and for $P_0,Z$ use the self-pairings
of Theorem~\ref{range}.

Failure of Borel extension alone does not prevent commutation.
For example, Miao, Xi, Li and Zhao \cite{miao} constructed a countable
complete lattice with a nonsober Scott space. Take a nonempty
irreducible closed set $C$ there that is not the closure of any point.
The opens meeting $C$ are closed under finite intersections by
irreducibility, so the rule $v(U)=1$ if $U$ meets $C$ and $0$
otherwise defines a continuous probability valuation. A Borel extension
would give $C$ measure one and the closure of each of its points
measure zero, since that closure misses part of $C$. Countability
precludes this.

A point of $U\cap C$ witnesses point-continuity, so commutation
also follows from \cite[Theorem~21 in the extended version]{jlp}. To see it directly, take
$\xi=v$. The two values are $\sup_{x\in C}\zeta(A_x)$ and
$\zeta(\bigcup_{x\in C}A_x)$. Given $x_1,\ldots,x_k\in C$ and
$\varepsilon>0$, each open
$\{z:\zeta(A_z\cap A_{x_i})>\zeta(A_{x_i})-\varepsilon\}$
meets $C$, hence their intersection meets $C$ at some $z$.
Adjoining the $A_{x_i}$ to $A_z$ increases its value by at most
$k\varepsilon$ by modularity. Let $\varepsilon$ decrease to zero
and take the directed union over the finite lists.

\subsection{Countable repetition}

For a dcpo $P$, let $P_\bot$ be obtained by adjoining a fresh least
element. On $(P_\bot)^{\mathbb N}$ define $\xi^{[n]}$ by integrating
the first $n$ variables in increasing order, from outermost to
innermost, each against $\xi$ on $P$, with the remaining variables
set to $\bot$. At $n=0$ this is the point valuation at the bottom
sequence. The inclusions and substitutions used here preserve directed
suprema. By Lemma~\ref{integration} these are continuous probability
valuations. Replacing a bottom coordinate by a variable increases
the value on opens. Thus
\begin{equation}\label{repeat}
                   \xi^{[\infty]}=\sup_n\xi^{[n]}
\end{equation}
is a continuous probability valuation, with the supremum taken
pointwise. Indeed the two sides of the modular identity pass to
increasing limits, and the suprema for directed continuity commute.
For a bounded nonnegative Scott-continuous function, integration
against this supremum gives the supremum of the integrals by the
finite sums in Lemma~\ref{integration}. For a pointed dcpo we may instead
use its existing bottom as the padding value.

\begin{theorem}\label{power}
Let $L_\infty,R_\infty$ be the two orders for
$\xi^{[\infty]},\zeta^{[\infty]}$, treating each sequence as one
variable and using the fresh bottoms in \eqref{repeat}. Then $L\le R$ on all opens
if and only if $L_\infty(B)=1$ implies $R_\infty(B)=1$ for every
Scott open $B$. In particular, commutation is equivalent to
agreement on the opens of value one after countable repetition.
If $L\le R$ fails, then among opens of $L_\infty$-value one the
infimum of the $R_\infty$-values is zero and is not attained.
\end{theorem}
\begin{proof}
Suppose $L\le R$. In a finite iteration, moving an integration
against $\zeta$ past an adjacent outer integration against $\xi$
can only increase the value. Indeed the remaining integrand is
bounded and Scott continuous, so the inequality extends to it
by the approximations in Lemma~\ref{integration}. Moving all the
$\zeta$ variables to the outside gives the inequality for
$\xi^{[m]},\zeta^{[n]}$ at every pair of lengths. Taking the
supremum over $m,n$ gives $L_\infty\le R_\infty$.

Conversely suppose $u=R(A)<L(A)=v$. Regard $A$ as an open on $P_\bot\times Q_\bot$
by excluding pairs with a newly adjoined bottom coordinate. This is Scott open,
since a directed family with both supremum coordinates nonbottom
has a cofinal part with both coordinates nonbottom. In the two
sequences test membership in $A$ at matching coordinates.
On any $k$ distinct coordinates the event of simultaneous success
has $R_\infty$-value $u^k$ and $L_\infty$-value $v^k$. Indeed,
for $L_\infty$ take both truncation lengths beyond the tested
coordinates. Integrating the second sequence first gives the
product of the $k$ factors $\zeta(A_{x_i})$. Each remaining
variable occurs in just one factor, so homogeneity gives $v^k$.
The reverse calculation gives $u^k$ and requires no interchange.
These values persist in all longer truncations.

Fix $0<\eta<1$. For $k\ge1$ put $m_k=\lceil k v^{-k}\rceil$. Since
$m_k u^k\le 2k(u/v)^k$, choose $K$ with
$\sum_{k\ge K}m_k u^k<\eta$. For each $k\ge K$ take $m_k$ blocks
of size $k$, all blocks being disjoint. Let $B$ be the open event
that some block consists entirely of successful tests. Its $R_\infty$-value is at most the displayed sum by finite subadditivity
and directed continuity. For $L_\infty$ the blocks of size $k$ alone give value
\[
                 1-(1-v^k)^{m_k}\ge 1-\exp(-k).
\]
Indeed the intersection of the success events of any $j$ of these
blocks has value $v^{kj}$, so the formula follows by finite
inclusion-exclusion. Thus $L_\infty(B)=1$ and $R_\infty(B)<\eta$.
The support criterion in Section~\ref{prelim} rules out zero.
\end{proof}

Even agreement on the full opens of \emph{every finite power}
does not suffice. Start with a noncommuting pair, adjoin bottoms,
and mix each valuation equally with the point valuation at its new
bottom. On the extended witness the discrepancy is divided by four.
But in any two finite powers of lengths $m,n$ the all-bottom term
has weight $2^{-(m+n)}$ in either order. Every proper open misses
this point, so only the whole space has value one.

\section{Prescribing the values in all orders}\label{allorders}

\subsection{A single valuation with full support}\label{binarysec}

Use $P_0=X\times Y_\bot$ and the proof of Theorem~\ref{range}(i)
with $p=1/2$, $q=1/9$ and $a=3/4$. Thus
\[
 \xi=\tfrac34\mu+\tfrac14\delta_Y,\quad
 \zeta=\tfrac34\alpha_{1/9}+\tfrac14\delta_T,\quad
 \theta(C)=\int_X\zeta(C_D)\,d\xi(D)\qquad(C\in\sigma(P_0)).
\]
Here $\theta=\theta_{1/2}$ has the two displayed marginals, and
its self-pairing on $A_0$ gives $(1/2,1)$. Let
$Z=P_0^{\mathbb N}$, again a spatial frame.
Put $\gamma=\theta^{[\infty]}$ on $Z$,
using the existing bottom of $X\times Y_\bot$. These mixtures make
$\gamma$ positive on every nonempty Scott open. Indeed each such
open contains the top sequence and hence a truncation of it with
$n$ top coordinates followed by bottoms. The corresponding term in
the finite iteration has weight $16^{-n}$.

For $z=((D_i,V_i))_{i\ge0}$ and $z'=((D'_i,V'_i))_{i\ge0}$ let
\[
                    B_i=\{(z,z'):V'_i\in D_i\}.
\]
Each $B_i$ is the inverse image of $A_0$ under the two
$i$th projections. Use $L,R$ for the two orders with $\gamma$
in both variables, $z$ outermost for $L$. Since each coordinate
has marginal $\theta$, we have
\[
 L(B_i)=\tfrac34\bigl(\tfrac34\cdot\tfrac19+\tfrac14\bigr)
                +\tfrac14=\tfrac12,\qquad R(B_i)=1 .
\]
In particular $Z$ also lies outside the classes $\mathbf E$ and
$\mathbf R$ of Section~1. The two pairings agree on every
product-open set, yet differ on $B_i$.
For any finite $F\subseteq\mathbb N$ we have
\[
 L\Bigl(\bigcap_{i\in F}B_i\Bigr)
 =\int_Z\prod_{i\in F}\zeta(D_i)\,d\gamma(z)
 =\prod_{i\in F}\int_X\zeta(D)\,d\xi(D)=2^{-|F|}.
\]
Take both truncations beyond $F$. For fixed $z$ each relevant
factor in the integral over $z'$ uses the second marginal of
$\theta$. The outer integral uses the first marginal. At each step
at most one factor depends on the current coordinate.

\begin{lemma}\label{binary}
There is an increasing family $(T_t)_{0\le t\le1}$ of Scott opens
in $Z\times Z$ with $T_0=\varnothing$, $T_1=Z\times Z$ and
\[
                 L(T_t)=t,\qquad R(T_t)=1\quad(0<t\le1).
\]
\end{lemma}
\begin{proof}
For $0<t<1$ put
\[
 T_t=\left\{(z,z'):\sum_{i\ge0}2^{-i-1}1_{B_i}(z,z')>1-t\right\}.
\]
The test is the union of the finite strict threshold tests, each
a union of finite intersections of the $B_i$. Under $L$ the first
$n$ tests $B_i$ induce uniform counting probability on the upper
sets of the Boolean cube. Indeed the values agree on principal
upper sets by the intersection formula, hence on their finite
unions by modularity. Therefore the $n$-term threshold test has
value $2^{-n}$ times the number of $0\le k<2^n$ with
$k/2^n>1-t$. The limit is $t$. If $2^{-n}<t$, the threshold is
met whenever all of the first $n$ tests succeed, a full event
under $R$.
\end{proof}

\begin{proof}[Proof of Theorem~\ref{range}(iii)]
For two variables and $s,t>0$, the open
$T_s\cap T_t^{\mathrm{op}}$ realizes $(s,t)$, where the
superscript interchanges the variables. Each intersection
preserves the desired value because the other factor has value
one in that order. For the general construction fix
$\sigma\in S_n$ and write $p_{ij}:Z^n\to Z^2$ for the projection
onto coordinates $i,j$ in that order. Put
\[
 D_\sigma(s)=\bigcup_{k=1}^{n-1}
    p_{\sigma(k),\sigma(k+1)}^{-1}(T_s),\qquad
 g_\sigma(s)=I_\sigma(D_\sigma(s)).
\]
Each term of this union has $I_\sigma$-value $s$. Enlarging one
term of a finite union increases its value by at most the
increase in that term, by modularity. Hence $g_\sigma$ is
increasing and $(n-1)$-Lipschitz, with endpoint values zero and
one. Every other order $\pi$ reverses at least one adjacent pair
of the list $\sigma(1),\ldots,\sigma(n)$. Therefore
$I_\pi(D_\sigma(s))=1$ for $s>0$.

For $0\le t\le1$ put
\[
 U_\sigma(t)=\bigcup_{g_\sigma(s)<t}D_\sigma(s),\qquad
 A(p)=\bigcap_{\sigma\in S_n}U_\sigma(p_\sigma).
\]
By continuity and surjectivity of $g_\sigma$ and directed
continuity on this chain, $I_\sigma(U_\sigma(t))=t$. If $t>0$,
the union uses some $s>0$, so every other order gives it value
one. Thus $A(p)$ realizes each strictly positive vector by
modularity, and $A(\mathbf0)=\varnothing$. Part (ii) excludes
every other vector. The strict inequality in the union ensures
that each $U_\sigma$ preserves directed suprema, including at
$t=1$. The $U_\sigma$ are nested in their scalar arguments.
Finite intersections commute with directed unions, so $A$
preserves directed suprema and binary meets.
\end{proof}

This selection cannot be required to preserve the empty meet.
The all-ones vector is the supremum of constant vectors with
entries $1-1/k$ for $k\ge2$. Their realizing opens all miss the
bottom of $Z^n$, and so does their union. For $n=2$, the theorem
also shows that the two distinct continuous extensions of the
topological product valuation given by $L,R$ are incomparable
in the pointwise order on Scott opens.

\subsection{The range between two open sets}

We first consider a finite family $v_1,\ldots,v_m$ of continuous
probability valuations on an arbitrary topological space $S$, where $m\ge1$. Write
$v(A)=(v_i(A))_{i=1}^m$. For opens $H\subseteq K$ put
\[
 \begin{split}
 \mathcal R(H,K)&=\{v(A): A\text{ open},\ H\subseteq A\subseteq K\},\\
 B(H,K)&=\prod_{i=1}^m[v_i(H),v_i(K)].
 \end{split}
\]
Write $h=v(H)$ and $b=v(K)$. For $H\subseteq U\subseteq K$ open,
let $E_i(U)$ be the largest open between $U$ and $K$ with the
same $i$th value as $U$. It exists since the opens in question
are closed under finite unions by modularity and under directed
unions by continuity. Set $C_i=E_i(H)$. For $p\in B(H,K)$
define $K_p$ by
\begin{equation}\label{cap}
 C_i=K\setminus\operatorname{supp}\nu_i,\qquad
 \nu_i(V)=v_i(H\cup V)-h_i,\qquad
 K_p=\bigcap_{i:\,p_i=h_i} C_i .
\end{equation}
An empty intersection means $K$. Indeed, $\nu_i$ is a finite
continuous valuation, and $C_i$ is its largest null open in $K$.
Thus $K_p$ is the largest permitted open on which the coordinates
at their lower bounds stay fixed.

A selection on $\mathcal D\subseteq\mathcal R(H,K)$ assigns each
$p\in\mathcal D$ an open $A(p)\in[H,K]$ with $v(A(p))=p$. We use the coordinatewise
order on vectors and inclusion on opens. Thus $p\vee q$ and
$p\wedge q$ denote the coordinatewise maximum and minimum.
A selection is monotone if $A(p)\subseteq A(q)$ whenever
$p\le q$ in $\mathcal D$. In the local tests below the selections
on different subsets need not agree on their overlap. In particular,
the open chosen for a vector may depend on its two companions.

\begin{theorem}\label{enlarge}
The following conditions are equivalent.
\begin{enumerate}
\item[(i)] On every interval of opens $H\subseteq A\subseteq K$,
each $v_i$ takes all values between $v_i(H)$ and $v_i(K)$.
Moreover, for every ordered pair $i\ne j$,
\[
                 \sup_{U\text{ open}}\bigl(v_j(U)-v_i(U)\bigr)=1 .
\]
\item[(ii)] For every $H\subseteq K$ and $p\in B(H,K)$,
\[
     p\in\mathcal R(H,K)\quad\Longleftrightarrow\quad
                p_i\le v_i(K_p)\quad(1\le i\le m).
\]
\item[(iii)] For every $H\subseteq K$, the range $\mathcal R(H,K)$
is dense in $B(H,K)$.
\end{enumerate}
In \textup{(iii)} it suffices to take $H=\varnothing$.

Assume these conditions and fix $[H,K]$. The range
$\mathcal R=\mathcal R(H,K)$ is convex and closed under nonempty
coordinatewise suprema. For each $i$ put
\[
                    \mathcal F_i=\{E_i(C_j):v_i(C_j)>h_i\}.
\]
\begin{enumerate}
\item[(a)] $\mathcal R$ is closed under binary minima if and only
if every $\mathcal F_i$ is a chain under inclusion.
\item[(b)] Every comparable pair in $\mathcal R$ has nested
realizations if and only if $v_k(U)=b_k$ for every $i$, every
$U\in\mathcal F_i$ and every $k\ne i$. In this case every chain in
$\mathcal R$ admits a monotone selection.
\end{enumerate}
The range admits a monotone selection if and only if the families
$\mathcal F_i$ satisfy both the chain and the value conditions.
Equivalently, each set $\{p,q,p\vee q\}$ with $p,q\in\mathcal R$
admits a monotone selection of its own. One can then choose
a global selection preserving binary meets and directed suprema.
Testing all pairs suffices for $m\le2$, but not for $m=3$.
The whole family admits a monotone selection if and only if
each subfamily of at most three valuations admits one on its
own entire range on $[H,K]$.
Two valuations at a time do not suffice.

Conditions \textup{(i)--(iii)} hold for the family
$(I_\sigma)_{\sigma\in S_n}$ on $Z^n$ for every $n\ge2$.
\end{theorem}
\begin{proof}
\emph{Attainment.}
Any open realizing $p$ lies in $K_p$. Assume (i) and
$p\le v(K_p)$. For each $i$ with $p_i>h_i$, choose an open $W_i$
with $v_i(W_i)<p_i-h_i$ and $v_j(W_i)=1$ for all $j\ne i$.
Indeed, for each $j\ne i$ choose opens on which $v_j-v_i$
tends to one, with the sum of the deficits
$1-v_j(U)+v_i(U)$ over all $j$ and all terms less than $p_i-h_i$. Their union works by subadditivity
and directed continuity. For $m=1$ use the empty set.

The open $H\cup(K_p\cap W_i)$ has $i$th value below $p_i$
and every other value equal to that of $K_p$. Enlarge it within
$K_p$ by scalar interpolation until its $i$th value is $p_i$.
Intersect these opens over $i$ with $p_i>h_i$, starting with $K_p$.
This realizes $p$, since intersecting with an open of full value
in $K_p$ preserves the corresponding coordinate by modularity.

Thus (ii) holds. It implies (iii) since every vector strictly above
the lower bound in each nonconstant coordinate is attained.
Conversely, suppose (iii) holds for all $[\varnothing,K]$.
Taking $K=S$ gives separation. Fix $i$ and $\eta>0$.
Start at $K$. While the $i$th value exceeds $\eta$, density below
the current open lets us decrease it by an amount in $(\eta/2,\eta)$.
After finitely many steps pass to $\varnothing$. Adjoining $H$ to each term
cannot increase any step by modularity. This gives scalar density
on every $[H,K]$. For $h_i<t\le b_i$ start at $U_0=H$ and choose
$U_{n+1}\in[U_n,K]$ with
$(v_i(U_n)+t)/2<v_i(U_{n+1})<t$. The union has value $t$,
proving (i).

If $r$ is a strict convex combination of two attained vectors,
or the supremum of a nonempty family of them, each coordinate at
its lower bound in $r$ is there in every contributing vector $p$.
Thus $K_p\subseteq K_r$ for all such $p$, so $r\le v(K_r)$.

\emph{Binary minima.}
For $U,V\in[H,K]$, modularity gives
\[
 V\subseteq E_i(U)
 \quad\Longleftrightarrow\quad
 v_i(V\cap U)=v_i(V).
\]
Consequently $E_i$ is monotone and idempotent, and nested opens
of equal $i$th value have the same image under $E_i$.
Also $E_i(U\cap W)=E_i(U)\cap E_i(W)$. Indeed, if $V$ lies in
the right-hand side, then by modularity
\[
 v_i(V\cap U\cap W)\ge v_i(V\cap U)+v_i(V\cap W)-v_i(V)=v_i(V).
\]
The reverse inclusion follows from monotonicity.

Suppose $\mathcal R$ is closed under minima and
$v_i(C_j)\le v_i(C_k)$. An open realizing
$v(C_j)\wedge v(C_k)$ lies in $C_j\cap C_k$ and has $i$th value
$v_i(C_j)$. Hence $C_j\subseteq E_i(C_k)$, so
$E_i(C_j)\subseteq E_i(C_k)$.
Conversely, if $\mathcal F_i$ is a chain, adjoining $K$ and $C_i$
keeps it a chain. This enlarged chain contains every $E_i(C_j)$,
since $E_i(C_j)=C_i$ when $v_i(C_j)=h_i$. Thus
\[
 v_i(K_p)=v_i(E_i(K_p))
       =\min\bigl(\{b_i\}\cup\{v_i(C_j):p_j=h_j\}\bigr).
\]
If this holds for every $i$, (ii) reduces to
$p_j=h_j\Rightarrow p\le v(C_j)$ for every $j$.
A minimum at a lower bound comes from one of the two vectors, so
this condition is preserved under binary minima. This proves (a).

\emph{Nested pairs.}
Write $q_i(t)$ for $b$ with coordinate $i$ replaced by $t$.
For $h_i<t\le b_i$ it belongs to $\mathcal R$ by (ii).
Suppose every comparable pair has nested realizations and
$t=v_i(C_j)>h_i$. Choose $U\subseteq V$ realizing $v(C_j)$ and
$q_i(t)$, respectively. Then $U\subseteq C_j$ and
$v_i(U)=v_i(V)$, so $V\subseteq E_i(C_j)$. This proves the
necessity of the value condition in (b).

\emph{Choosing the opens.}
Assume that value condition. We construct a selection on
any chain $\mathcal D\subseteq\mathcal R$ and, if all the families
$\mathcal F_i$ are chains, on $\mathcal D=\mathcal R$ itself. In either case, for each $i$
the family
\[
             \{E_i(K_p):p\in\mathcal D,\ p_i>h_i\}
\]
is a finite chain whose members have $k$th value $b_k$ for $k\ne i$.
Indeed, there are only finitely many possible $K_p$, and they are
nested when $\mathcal D$ is a chain. For $p_i>h_i$, each factor
$C_j$ of $K_p$ satisfies $v_i(C_j)\ge p_i>h_i$.
Thus $E_i(K_p)$ is a finite intersection of members of $\mathcal F_i$,
possibly the empty intersection $K$. Each such intersection retains
the stated values by modularity, and when $\mathcal F_i$ is a chain
any nonempty finite subfamily has a least member.

Place $C_i$ at $h_i$, $K$ at $b_i$, and each member of the displayed
chain at its $i$th value. All these opens contain $C_i$ and are fixed by $E_i$, so those
at the same level coincide. If $h_i=b_i$ there is just $K$.
Bisect each gap recursively. At a midpoint $t$, apply (ii) on the
interval between the neighbouring opens to realize $q_i(t)$.
Its $i$th coordinate lies strictly between the endpoints and its
other coordinates are at their respective upper bounds. Thus every
nonconstant coordinate is strictly above its lower bound.

Set $U_i(h_i)=C_i$ and, for $t>h_i$, let $U_i(t)$ be the union
of the chosen opens at levels strictly below $t$.
The levels in $(h_i,t)$ are cofinal below $t$, so directed
continuity gives $v(U_i(t))=q_i(t)$ for $t>h_i$.
Each level strictly below a directed supremum is strictly below
some term, so $U_i$ preserves directed suprema.
For $p\in\mathcal D$ and $p_i>h_i$ we retain the inclusion
\[
 U_i(p_i)\subseteq U_i(v_i(K_p))\subseteq E_i(K_p).
\]
Consequently
\[
 A(p)=\bigcap_i U_i(p_i)
     =K_p\cap\bigcap_{p_i>h_i}U_i(p_i)
\]
realizes $p$. Indeed, intersecting $U_i(p_i)$ with $K_p$ costs
no $i$th value by the inclusion above. The other factors with
positive increments have $i$th value $b_i$, and $K_p$ fixes the
coordinates at their lower bounds. The choice is monotone, proving
(b). On the whole range it preserves binary meets by nesting
and directed suprema because finite intersections commute with
directed unions.

\emph{Three vectors.}
Suppose each $\{p,q,p\vee q\}$ admits a monotone selection.
Comparable pairs are included. For arbitrary $p,q$, take opens
$U,V,W$ realizing $p,q,p\vee q$ with $U,V\subseteq W$. Then
\[
             p\vee q\le v(U\cup V)\le v(W)=p\vee q .
\]
By modularity $v(U\cap V)=p\wedge q$. Thus the range is closed
under binary minima, and (a), (b) and the construction above give
the global selection. The converse follows by restriction.
For $m\le2$ each $\mathcal F_i$ has at most one member, so pairs
suffice. Moreover, each comparison in (a) and each equality in
(b) uses at most three indices. Deleting other valuations leaves
the relevant $C_j$ and $E_i$ unchanged. This proves the assertion
about subfamilies. The examples below show sharpness.

One can use a fixed finite list of tests. First take the
$\binom{m}{2}$ triples with $p=v(C_j),q=v(C_k)$, $j<k$.
These give exactly the minima used to prove the chain condition.
For each $i$ with $\mathcal F_i\ne\varnothing$, choose $j$ minimizing
$t=v_i(C_j)$ subject to $t>h_i$. Test just the pair
$v(C_j)\le q_i(t)$. The argument for (b) gives the required
values on $E_i(C_j)$. This is the least member of $\mathcal F_i$,
since nested $E_i$-fixed opens at equal levels coincide.
Hence all members satisfy the value condition. This uses at most
$m$ additional pairs.

\emph{Iterated integrals.} Fix $\sigma$ and choose two variables in their order of
appearance in $\sigma$. Pull back $T_t$ of Lemma~\ref{binary} to
these variables to obtain $U_t$. The other variables integrate
out as constants, so $I_\sigma(U_t)=t$. The function
\[
                t\longmapsto I_\sigma(H\cup(K\cap U_t))
\]
is increasing and $1$-Lipschitz. Indeed for nested opens, union
with a fixed open and intersection with it split the original
difference of values into two nonnegative differences by modularity.
The function therefore takes every value between its endpoints.
For $\pi\ne\sigma$ choose two variables in opposite relative
orders in $\sigma$ and $\pi$, listing them as in $\sigma$.
Then $I_\pi(U_t)=1$ whenever $t>0$, which proves (i).
\end{proof}

Samet \cite[Theorem~1, p.~537]{samet} gives selections for
finite nonatomic vector measures on a $\sigma$-algebra, continuous for
the pseudometric of symmetric difference induced by a prescribed
finite nonatomic measure. Our selections take values in
the opens ordered by inclusion. The three-vector argument shows
that every monotone selection on the whole range satisfies
\[
 v_i(A(p)\cup A(q))-v_i(A(p)\cap A(q))=|p_i-q_i|.
\]
Conversely, suppose that for each pair $p,q$ one can choose
realizations $U,V$ satisfying all $m$ equalities simultaneously.
By modularity this means $v(U\cup V)=p\vee q$. Hence $U,V,U\cup V$
give the required local choice, using the union for the larger
vector if the two are comparable.

Kukushkin \cite{kuk} studies increasing selections under several
order conditions on the fibres. Even the weak Veinott condition
can fail here. For Lebesgue probability on $[0,1]$, take disjoint
opens of measures $1/4$ and $1/2$. Their intersection does not
realize the smaller value, and their union does not realize the
larger one. Yet the initial intervals $[0,t)$ give a monotone
selection on the whole range.

\paragraph{Scalar interpolation}
For a finite atomless Borel measure, the scalar condition in
Theorem~\ref{enlarge}(i) follows from Kellerer
\cite[Proposition~1, pp.~209--210]{kellerer} on the subspace
$K\setminus H$. A relatively open set $(K\setminus H)\cap U$
lifts to $H\cup(K\cap U)$. We combine his small-set argument
with the method of Goubault-Larrecq and Jia
\cite[Lemmas~4.1 and~4.2(1) in the preprint]{glj}, who split off a
multiple of a zero-one valuation when a least positive finite
value exists. We work with increments above a fixed open set,
without assuming that their positive infimum is attained.

A continuous probability valuation $v$ interpolates on every
interval of opens if and only if it admits no decomposition
$v=w+a\rho$ with $a>0$, $w$ a finite continuous valuation
and $\rho$ a $\{0,1\}$-valued continuous probability valuation.
Indeed, given such a decomposition, let $N$ be the union of all
$\rho$-null opens. Then $\rho(N)=0$, and every open strictly
containing $N$ has $v$-value at least $v(N)+a$.

Conversely, suppose $v(H)<t<v(K)$ is missed on $[H,K]$.
Take a maximal $M\in[H,K]$ with $v(M)\le t$ by Zorn's lemma,
since directed continuity preserves the bound along nonempty chains.
Then
\[
 \delta=\inf_{M\subsetneq A\subseteq K,\ A\ \mathrm{open}}
             (v(A)-v(M))\ge t-v(M)>0.
\]
Choose an open $M\subsetneq B\subseteq K$ with $v(B)-v(M)<2\delta$.
Let $\rho(U)$ be one if $U$ meets $B\setminus M$ and zero otherwise.
It sends arbitrary unions to suprema. If $U,V$ both meet $B\setminus M$,
the opens $M\cup(B\cap U)$ and $M\cup(B\cap V)$ each have value at
least $v(M)+\delta$. Their union lies in $B$, so the value of their intersection exceeds
$v(M)$ by modularity. Thus $\rho$ preserves binary intersections
as well, so it is a continuous probability valuation.

For $U\subseteq V$ with $\rho(U)=0$ and $\rho(V)=1$, put $C=B\cap V$.
Modularity and $C\cap U\subseteq C\cap M$ give
\[
 v(V)-v(U)\ge v(C)-v(C\cap U)
       \ge v(M\cup C)-v(M)\ge\delta .
\]
Hence $v-\delta\rho$ is monotone and modular. It preserves directed
suprema since $\rho$ is eventually constant on every directed
family. This gives the decomposition.

For the analogous obstruction to strong continuity of charges on
Boolean algebras see \cite[Proposition~4.6, pp.~1097--1098]{bvw}.
On opens, pointwise domination is insufficient. On $[0,1]$ with
the upper ray topology, uniform probability dominates $\delta_0$,
but subtracting $a\delta_0$ violates monotonicity on
$(s,1]\subseteq[0,1]$ for $0<s<\min(a,1)$.

Both directions of separation matter in (i). On the real line
with opens $\varnothing,\mathbb R$ and the rays $(a,\infty)$,
take the uniform probabilities on $[0,1]$ and $[1,2]$.
Each interpolates on every interval of opens by moving the
endpoint. The ray $(1,\infty)$ has values $(0,1)$, but the first
value never exceeds the second. The range consists of two sides
of the unit square.

\paragraph{A reduction to Borel measures}
The scalar criterion also follows from the extension theorem of
Alvarez-Manilla \cite{am} and Kellerer's Proposition~1. The
reduction preserves even the joint ranges on intervals.
Here $S$ is the arbitrary topological space of this subsection,
and $\mathcal O(S)$ denotes its family of open subsets.
Put~$D=\mathcal P(\mathcal O(S))$ with the inclusion order and
$j(x)=\{U\in\mathcal O(S):x\in U\}$, as in the standard embedding
for $T_0$ spaces \cite[Lemma~II-3.4]{ghk}. The Scott topology of
$D$ has the compact open basis $\{\uparrow F:F\text{ finite}\}$.
Thus $j$ is continuous, and $j^{-1}({\uparrow\{U\}})=U$ for every
open $U$. We do not need injectivity.
The space $\Sigma D$ is sober. For a nonempty irreducible closed
family, every finite
subset of its union belongs to the family by irreducibility and
downward closure. Thus the union belongs to the family by directed
closure and is its greatest member.
Consequently each $j_*v_i$ extends to a Borel probability on
$\Sigma D$ \cite[Theorem~5.3, p.~69]{kl}.

For opens $H'\subseteq K'$ in $\Sigma D$,
inverse image maps $[H',K']$ onto $[j^{-1}H',j^{-1}K']$:
lift $U$ to $H'\cup(K'\cap{\uparrow\{U\}})$. Conversely, lift $[H,K]$ using
$K'={\uparrow\{K\}}$ and $H'=K'\cap{\uparrow\{H\}}$.
Values are preserved coordinatewise.

If an extension has an atom of mass $a>0$, its restriction to the
atom and its remainder descend to additive components of $v_i$.
Indeed, two opens with equal inverse images differ by a null set,
as is seen by taking their intersection. The descended functions
are modular. For $U\subseteq V$ choose nested lifts by
intersecting a lift of $U$ with a lift of $V$. Each component's
increment is nonnegative and bounded by $v_i(V)-v_i(U)$.
This proves monotonicity and, on taking directed limits, continuity. The first, divided by $a$, is zero-one.
Thus in the absence of a zero-one summand of positive weight the
extension is atomless, and Kellerer's result on $K'\setminus H'$
gives scalar interpolation. The reduction uses only inverse images of opens and need not
yield a Borel extension on $S$.

\paragraph{Open and measurable ranges}
For finite atomless measures on a $\sigma$-algebra, the Lyapunov
theorem gives a compact convex range
\cite[Theorem~4 and Remark~(a), pp.~66--68]{dww}.
Kellerer \cite[Propositions~2 and~3, p.~211]{kellerer}
characterizes when open sets realize the entire Borel vector range.
Wulbert \cite[Corollary~5.2, pp.~13--14]{wulbert} gives related
criteria for cozero sets in the Baire setting and for sets agreeing
modulo null sets with both an open and a closed set.
In Theorem~\ref{enlarge} the hypothesis is density in the box
on every interval. The question is which individual vectors occur
when the open range may fail to be closed.

For example, take two sequences in $[0,1]$ with disjoint dense
ranges and no repetitions. Each sequence $(y_k)_{k\ge1}$ gives an
atomless probability of full support on the unit square by assigning
mass $2^{-k}$ uniformly to $[0,1]\times\{y_k\}$. Second countability gives directed continuity on opens.
Deleting the first $k$ segments of either sequence leaves an open
set of mass $2^{-k}$ for that measure and one for the other.
Thus Theorem~\ref{enlarge} gives the open range
$\{\mathbf 0\}\cup(0,1]^2$. The Borel range is $[0,1]^2$, since
one can select lengths independently on the two families of segments.

For the iterated integrals on $Z^n$, no $I_\sigma$ has a Borel
measure extension. Indeed, projection
onto the $X$ component of block zero in any variable has marginal
$\xi=\tfrac34\mu+\tfrac14\delta_Y$. In the proof of
Theorem~\ref{main}, each $W^{U_i}$ has $\xi$-value one but their
intersection lies in $\mathcal H$ of $\xi$-value $1/4$. A Borel
extension would push forward to a measure contradicting this.
The convexity theorem for modular functions of Avallone
\cite[Theorem~2.1]{ava} assumes a complemented lattice. Here all
nonempty opens contain the top element, so no nonempty proper
open has a complement.

\paragraph{Why pairs can fail and triples are needed}
Take $K=Z^2$. Fix $x\in T$ and put $C=\{z:x\in V_0\}$, so
$\gamma(C)=\zeta(E_x)=1/3$. For $F=C\times Z$ both orders give
$1/3$. Every Scott open $A\supseteq F$ satisfies
\[
                I_\sigma(A)=\tfrac13+\tfrac23 I'_\sigma(A),
\]
where $I'_\sigma$ uses $\gamma_{Z\setminus C}$ in the first
coordinate and $\gamma$ in the second. This is the decomposition
in the proof of Theorem~\ref{local} with $U=Z$ and $V=C$.
By the support criterion in Section~\ref{prelim} the two increments
vanish together. Hence for lower bound $F$ the target $(1/3,1/2)$
is impossible.

Now take $H=F\cap B_1$. For each finite set $J$ of positive indices,
\[
 L\Bigl(F\cap\bigcap_{j\in J}B_j\Bigr)=\tfrac13\,2^{-|J|}.
\]
In the calculation preceding Lemma~\ref{binary}, the additional
factor $1_C(z)$ uses only block zero. Also $R(H)=R(F)=1/3$ since
$R(B_1)=1$. Thus $h=(1/6,1/3)$. The opens $F$ and
$B_1\cap(F\cup B_2)$ realize $(1/3,1/3)$ and $(1/3,1)$ above $H$.
The latter has first value $1/6+1/4-1/12$ and contains
$B_1\cap B_2$.

No realizations $P\subseteq Q$ of these two vectors are possible.
Indeed, $R(P\cup F)=1/3$ by modularity since $P\cap F\supseteq H$.
Hence $L(P\cup F)=1/3$ by the case above $F$. Adjoining $F$ to
$Q\supseteq P$ cannot cost more in $L$ than adjoining it to $P$.
Thus $L(Q\cup F)=1/3$, forcing $R(Q\cup F)=1/3$, a contradiction.
Here each $\mathcal F_i$ has at most one member, so the range is
closed under binary minima by Theorem~\ref{enlarge}(a).

Conversely, nested pairs need not give a global choice, even on
$[0,2]\times[0,1]$ with its usual topology. Take normalized length
on the bottom edge and area on the left and right unit squares,
respectively. For nested opens $U\subseteq V$, the values on
$U\cup(V\cap\{(s,w):s<r\})$ vary continuously with $r$ since
vertical lines are null for all three measures.
In either square, in local coordinates $(u,w)$, take the open set
\[
            0<u<1,\qquad w<y,\qquad (w>0\ \text{or}\ u<x).
\]
For $0\le x,y\le1$ with $x>0\Rightarrow y>0$, this has bottom
length $x$ and area $y$, and increases in both parameters.
Conversely, positive bottom length in a half forces positive
area there. Thus the range on the full interval consists of
\[
 ((x_1+x_2)/2,c,d),\qquad
 x_1>0\Rightarrow c>0,\quad x_2>0\Rightarrow d>0
\]
with all parameters in $[0,1]$. Taking both lengths one with
areas tending to zero, or both lengths zero with just one area
one, gives separation. These Borel probabilities are continuous
on opens by second countability.

Given comparable targets, choose lengths for the smaller, increase
the two areas and distribute the required extra length over the
halves of positive area. The displayed opens then give nested
realizations. Yet
\[
                (1/2,0,1),\qquad(1/2,1,0),\qquad(1/2,1,1)
\]
admit no monotone selection. The first two targets force full
bottom length on opposite halves, so an open containing both
realizations has first value one. Even testing all two-coordinate
subfamilies misses this obstruction. For targets $(a,c)$ set
$(x_1,x_2,c,d)=((2a-1)^+,\min(2a,1),c,1)$.
For $(a,d)$ interchange the halves, and for $(c,d)$ take both
lengths zero. These choices are monotone.

\subsection{Selection on prescribed subsets}

Suppose we seek a selection on $\mathcal D\subseteq\mathcal R$
and may test only subsets of $\mathcal D$.
Call $\mathcal D$ a \emph{minimal failure} if it has no monotone
selection but every proper subset does. For extension of partially defined monotone
maps into an antichain, Z\'adori \cite[Proposition~3.2, p.~88]{zadori}
identified the minimal obstructions as alternating paths whose
endpoints have distinct prescribed colours. Here each target
prescribes a fibre of opens. In part (b) below, equality of one
coordinate forces a common $E_i$-image along such a path.

\begin{proposition}\label{fence}
Assume Theorem~\ref{enlarge}(i) and fix an interval whose
range $\mathcal R$ has no monotone selection. For every positive integer
$r$ there is a subset of $\mathcal R$ with no monotone selection
although each subset of at most $r$ of its vectors has one.
\begin{enumerate}
\item[(a)] If some comparable pair has no nested realizations,
there is a countable chain with a greatest element on which every
finite subset admits a monotone selection but the chain does not.
\item[(b)] If every comparable pair has nested realizations, then
for each $n\ge1$ there is a minimal failure of size $2n+1$.
\end{enumerate}
\end{proposition}

\begin{proof}
\emph{A chain.} Recall that $q_i(t)$ replaces the $i$th entry of $b$
by $t$. In (a) there are $i,j$ with
$t=v_i(C_j)>h_i$ for which $E_i(C_j)$ fails the value condition.
By scalar interpolation take increasing $U_n\in[H,C_j]$ with
$v_i(U_n)$ strictly increasing to $t$. Adjoin $q_i(t)$ to the
chain of vectors $v(U_n)$. Above any $U_n$ the top vector can
be realized by Theorem~\ref{enlarge}(ii) on $[U_n,K]$, since it
increases every nonconstant coordinate strictly. Thus every finite subset admits a selection.
Conversely, if infinitely many of the lower points are selected
below a realization $V$ of the top, their opens lie in $C_j$,
so $v_i(V\cap C_j)=t=v_i(V)$. Thus $V\subseteq E_i(C_j)$,
contrary to the missing value.

\emph{Odd sizes.} In (b) the chain condition fails. Choose $i,j,k$
with $E_i(C_j),E_i(C_k)$ incomparable. Then
\[
 t=\min\{v_i(C_j),v_i(C_k)\}>v_i(C_j\cap C_k).
\]
Indeed, if $v_i(C_j)=t=v_i(C_j\cap C_k)$, then
$C_j\subseteq E_i(C_k)$, and similarly with $j,k$ exchanged. Also $v_j(C_k)>h_j$ and
$v_k(C_j)>h_k$, since otherwise $C_j,C_k$ would be nested.
Choose
\[
 h_j=x_0<\cdots<x_n=v_j(C_k),\qquad
 h_k=y_0<\cdots<y_n=v_k(C_j).
\]
Take nested opens $J_0=C_j,\ldots,J_n=E_j(C_k)$ realizing
$q_j(x_s)$ for $1\le s\le n$, and similarly
$J_0'=C_k,\ldots,J_n'=E_k(C_j)$ realizing $q_k(y_s)$ for $s>0$.
The last opens have the required values by the value condition.
At intermediate levels use Theorem~\ref{enlarge}(ii) between the
preceding and last opens, as in the bisection argument.

Choose $X\subseteq E_i(C_j)$ and $Y\subseteq E_i(C_k)$ in $[H,K]$
both realizing $q_i(t)$, by (ii) on the two intervals starting at $H$. On the grid consider
\[
          X\cap J_s\cap J_r',\qquad Y\cap J_s\cap J_r'.
\]
For $s,r>0$ these two choices have the same vector, with entries
$t,x_s,y_r$ at $i,j,k$ and all others at their upper bounds.
Use the first choice at $(0,n)$ and the second at $(n,0)$.
The former is $X\cap C_j$ since $C_j\subseteq J_n'$, and
its three entries are $t,h_j,y_n$ by $X\subseteq E_i(C_j)$
and the full $k$th value of $X$. Similarly the latter has entries
$t,x_n,h_k$. At the endpoints the remaining coordinates are
those of $v(C_j)$ and $v(C_k)$, respectively, since $X,Y$ have
full value there. They are bounded by the corresponding entries
of their neighbours.

Take the vectors at the grid points
\[
 (s,n-s)\quad(0\le s\le n),\qquad
 (s+1,n-s)\quad(0\le s<n).
\]
Their only strict comparisons form the alternating path from
$(0,n)$ to $(n,0)$, each point of the second list lying above its
two neighbours. The $j,k$ coordinates exclude all other comparisons.
On each piece left by deleting a vertex use the choice for the
endpoint it contains, or either choice if it contains neither.
Along the full path the $i$th value is constant, so nested realizations
would all have the same image under $E_i$. Their two endpoint opens
would then intersect in $i$th value $t$, impossible since they
lie respectively in $C_j,C_k$.

\end{proof}

\subsection{A path test for two coordinates}

Suppose $m=2$ and fix $[H,K]$ as in Theorem~\ref{enlarge}.
Use the product order, so $p<q$ means $p\le q$ and $p\ne q$.
A path in $\mathcal D\subseteq\mathcal R$ starts at a point $p$
with $p_j=h_j$ and initial bound $U=C_j$. At each step within
$\mathcal D$ one may
\begin{itemize}
\item descend to $q<p$, keeping $U$,
\item ascend to $q>p$ with $q_i=p_i$, replacing $U$ by $E_i(U)$.
\end{itemize}
A path fails the test if its endpoint $q$ satisfies $q\not\le v(U)$
for the resulting bound $U$. All paths are finite, possibly of length zero.

\begin{theorem}\label{paths}
Assume Theorem~\ref{enlarge}(i). A finite $\mathcal D\subseteq\mathcal R$
admits a monotone selection if and only if every path passes the test.
It suffices to test paths without repeated vertices.
In a finite minimal failure exactly one path without repeated
vertices fails. It visits every vertex.

For a labelling of the coordinates put $T_0=C_2$ and
$T_k=E_1(T_{k-1})$ for odd $k$, $T_k=E_2(T_{k-1})$ for even $k>0$.
Write
\[
 c=v_1(T_0),\qquad F=T_1,\qquad d=v_2(T_1),\qquad e=v_1(T_2).
\]
For each integer $r\ge2$ a minimal failure of size $r$ exists in
$\mathcal R$ exactly when the corresponding condition holds for
at least one labelling.
\[
\begin{array}{c|l}
 r=2 & c>h_1,\quad d<b_2\\
 r\ge4\ \text{even} & c>h_1,\quad h_2<d<b_2\\
 r\ge3\ \text{odd} & c>h_1,\quad h_2<d<b_2,\quad e<b_1
\end{array}
\]
For $r\ge3$ there is a minimal failure consisting of a chain
of size $r$ if and only if, for some labelling,
\[
                 c>h_1,\qquad d>h_2,\qquad T_r\ne K .
\]
Under the condition in the odd row there is also a countably
infinite minimal failure.
\end{theorem}

\begin{proof}
\emph{Path bounds.}
In a monotone selection the chosen open starts inside $C_j$.
It stays within the bound on a descent. On an ascent the two
opens are nested with equal $i$th value, so their $E_i$-images
coincide. This proves necessity. Since all updates are monotone
and enlarge the bound, deleting a loop can only shrink the final bound.

\emph{Two layers.}
To check all paths at once, give each point $p$ two copies $(p,i)$.
In layer $i$ allow all descents and the ascents fixing coordinate
$i$, at zero cost. Switching layers at one point costs one.
Let $r_i(p)$ be the least cost to reach $(p,i)$ from any
$(q,j)$ with $q_j=h_j$, or $\infty$ if unreachable. A finite
distance is at most $2|\mathcal D|-1$ by deletion of cycles. For the
standard use of shortest paths for difference constraints see
Dechter, Meiri and Pearl \cite[Corollary~3.2, p.~69]{dmp}.

For $j\ne i$ put
\[
 U_{i,0}=C_i,\quad U_{i,k+1}=E_i(U_{j,k}),\quad U_{i,\infty}=K,
 \quad S_i(p)=U_{i,r_i(p)} .
\]
Each sequence is increasing by monotonicity, starting with
$C_i\subseteq E_i(C_j)$. Dropping the switches from a walk
from a source to layer $i$ with $k$ switches gives a path with
bound contained in $U_{i,k}$.
Indeed, $U_{i,k}$ is fixed by $E_i$, and switching layers enlarges
it to $E_j(U_{i,k})$. Thus if all paths pass, $p_i\le v_i(S_i(p))$.
We show that these $2|\mathcal D|$ inequalities suffice once the
distances and the opens $S_i(p)$ have been computed.

The free steps give $S_i(p)\subseteq S_i(q)$ for $p<q$, with
equality when $p_i=q_i$. Switching gives
$r_i(p)\le r_j(p)+1$, hence $S_i(p)\subseteq E_i(S_j(p))$.
If one layer at $p$ is unreachable, both bounds there are $K$.
Also $S_i(p)=C_i$ if $p_i=h_i$.

\emph{Choosing opens from the top down.}
Fix $i$ and write $x=p_i$. Points at level $x$ are comparable,
so $S(x)=S_i(p)$ is well defined. The opens $S(x),C_i,K$ form a
chain of $E_i$-fixed opens. Place them at their $i$th values,
which agree only for equal opens. Insert the missing target
levels by scalar interpolation. Write $L_x$ for the open at level $x$.
Then $L_{h_i}=C_i$ and $L_x\subseteq S(x)$ since $x\le v_i(S(x))$.

Visit the target levels $x>h_i$ in decreasing order. Let $x^-$
be the preceding level in the increasing list of targets with
$h_i$ adjoined. Intersect $S(x)$ with all previously chosen $X(y)$
for which some $p<q$ have $p_i=x$, $q_i=y$. Call the intersection
$V$. Choose
\[
 L_{x^-}\subseteq X(x)\subseteq V,\qquad
 v_i(X(x))=x,\qquad v_j(X(x))=v_j(S(x)).
\]
Indeed, each such $X(y)$ contains $L_{y^-}\supseteq L_x$
and has full $j$th value in $S(y)\supseteq S(x)$. Thus
$v_j(S(x)\cap X(y))=v_j(S(x))$. Finite intersections preserve
this equality by modularity, so $V$ contains $L_x$ and retains
the $j$th value of $S(x)$.
Theorem~\ref{enlarge}(ii) on $[L_{x^-},V]$ applies since the
$i$th target strictly exceeds $x^-$ and the other target is
the upper value.

Set $X(h_i)=C_i$. The opens $X_i(p)=X(p_i)$ increase with $p$.
Since $X_j(p)\subseteq S_j(p)$ with equal $i$th values,
\[
     X_i(p)\subseteq S_i(p)\subseteq E_i(S_j(p))=E_i(X_j(p)).
\]
Thus $X_1(p)\cap X_2(p)$ retains both prescribed values.

\emph{Minimal paths.}
A finite set is a minimal failure precisely when its points
can be listed as a path with the following properties. The first
point is the unique point with a coordinate at its lower bound.
The bound is exceeded for the first time at the last point.
No permitted step goes forward past an intervening point.

Indeed, take a shortest failing path in a minimal failure.
It visits every point once. It cannot start by descending, as
one could start at the next point with the same bound. Nor can
it start at $h$. If the first ascent from $h$ fixes coordinate
$i$, the next point is still on the $i$th lower boundary.
Restarting there gives $C_i=E_i(H)\subseteq E_i(C_j)$ for either
initial choice $j$. By monotonicity the shorter path still fails.
Thus the initial point has exactly one coordinate $j$ at its
lower bound. The first ascent fixes $i\ne j$, and $E_i(C_j)$
contains both $C_i$ and $C_j$. Any later boundary point would
therefore allow a restart. A forward shortcut cannot enlarge
the final bound. A descent keeps the earlier bound. An ascent fixing $i$
skips a segment which must itself have used $E_i$ at least once
to increase the other coordinate.
Conversely, without a shortcut every path without repetitions
from the unique starting point is a prefix of the list.
This proves minimality and uniqueness.

\emph{Finite sizes.}
The first row follows from Theorem~\ref{enlarge}(b).
Relabel so that the path starts at $(x,h_2)$ with $h_1<x\le c$.
The first ascent fixes coordinate one and gives bound $F$.
If $d=h_2$ it fails immediately. Until an ascent fixing coordinate
two, the first coordinate cannot increase and the bound remains $F$.
If $d=b_2$ there can be no failure, since such an ascent gives $K$.
If $e=b_1$, the new bound permits every first value.
The second coordinate cannot increase until an ascent fixing
coordinate one gives bound $K$. Thus when $e=b_1$ every ascent on the failing path fixes
coordinate one. Consecutive steps in the same direction would
give a shortcut. The path starts and ends with ascents, so it
has an even number of vertices.

Conversely, suppose $c>h_1$ and $h_2<d<b_2$. Choose
\[
 c\ge x_1>\cdots>x_n>h_1,\qquad h_2=y_0<y_1<\cdots<y_n
\]
and list the points in pairs
\[
         P_s=(x_s,y_{s-1}),\quad Q_s=(x_s,y_s)\qquad(1\le s\le n).
\]
For size $2n$ take $y_{n-1}<d<y_n\le b_2$. For size $2n+1$
assume $e<b_1$, take $y_n=d$ and append $(b_1,d)$.
All points are attainable by Theorem~\ref{enlarge}(ii), using
$C_2$ at the lower boundary. Among the $P_s,Q_s$ only neighbours
are comparable. From $Q_1$ onwards the bound stays at $F$ along
these pairs. In the even case only $Q_n$ exceeds it. In the odd
case only $Q_n$ can step up to the added point, since
$x_s\le c\le e<b_1$. There the new bound $T_2$ has first value
$e<b_1$. The minimal-path criterion applies in both cases.

\emph{Chains.}
A turn on a chain gives a shortcut. Its endpoints are comparable.
If the shortcut goes up, monotonicity of the coordinates between
the two endpoints forces equality in the coordinate fixed by the
original ascent. For example, if $p<q>r$ and $p<r$, then
$p_i=q_i$ implies $p_i\le r_i\le q_i$. The other turn is similar.
Thus a minimal failing path only ascends, alternately fixing the two
coordinates. Its last bound is $T_{r-1}$. The coordinate increased
last must exceed its value there, so $T_r\ne K$.

Conversely, under the chain condition displayed in the statement,
start at $(x,h_2)$ with $h_1<x<c$. Take $r-1$ upward steps,
increasing alternately the second and first coordinates. Until
the last step stay strictly below $(c,d)$ in both coordinates.
On the last step increase the moving coordinate to its upper
bound. For the coordinate $i$ increased last,
$T_r=E_i(T_{r-1})$ equals $K$ exactly when
$v_i(T_{r-1})=b_i$. Thus the last increase exceeds its bound.
Every point is attainable by Theorem~\ref{enlarge}(ii),
and any two nonconsecutive points
differ in both coordinates. Thus only the last step fails and
there is no shortcut.

\emph{A countable minimal failure.}
Under the odd-row condition use the same pairs $P_s,Q_s$ for
all $s\ge1$, with $x_s$ strictly decreasing in $(h_1,c]$ and
$y_s$ strictly increasing from $y_0=h_2$ to the limit $d$.
Add a greatest point $(b_1,d)$. Along every finite prefix, the first bound is $C_2\subseteq F$,
each ascent applies $E_1$ and each descent preserves the bound.
Thus all chosen opens on the sequence must lie in $F$. The open $V$ at the
greatest point would satisfy $v_2(V\cap F)\ge\sup_n y_n=d$,
forcing $V\subseteq E_2(F)$, contrary to $e<b_1$.

Without the greatest point the entire sequence is selectable.
Indeed, on $[H,F]$ choose nested opens for $(x,d)$, $h_1<x\le c$,
by the bisection in Theorem~\ref{enlarge}. On $[C_2,F]$ choose
nested opens for $(c,y)$, $h_2\le y\le d$, by scalar interpolation.
Their intersections realize the entire strip $(h_1,c]\times[h_2,d]$
monotonically. Deleting a term of the sequence leaves a finite prefix
and a tail with no comparisons between them. A nonempty prefix
has an upper bound $(x_1,y_{\max})$ in the strip with $y_{\max}<d$.
Above its realizing open choose $V$ for $(b_1,d)$ by
Theorem~\ref{enlarge}(ii), since both coordinates increase
strictly. For an empty prefix take any such $V$. The tail has $x>h_1$ and $y>h_2$ throughout. In $[H,V]$ use
bisection separately for $(x,d)$ and $(b_1,y)$ at these positive
increments, then intersect. This selects the tail inside $V$.
\end{proof}

Every integer $N\ge2$ occurs as the largest size of a finite
minimal failure that is a chain. On $N+2$ disjoint copies of
$(0,1)$, numbered from one, take unions of initial intervals $(0,s_k)$ subject to
$s_{k+1}>0\Rightarrow s_k>0$. These rules are preserved by
coordinatewise suprema and binary minima. The averages of the
odd and even lengths, respectively, are continuous probability
valuations. Linear interpolation gives scalar interpolation.
Taking one parity at length one and the other at length
$t\downarrow0$ gives separation. On the full interval $C_1$
is empty and $T_k$ consists of the first $\min(k+1,N+2)$ copies.
Thus exactly the sizes $2,\ldots,N$ occur for chains.
When $N=2$ the unrestricted finite sizes are all the even ones.

\paragraph{Two orders on a fixed interval}
For $L,R$ on $Z^2$ we can realize the finite minimal failures
on chains of every size greater than one, all on a single interval. Write
$G=C\times Z$ for the cylinder used above and $B_1^{\mathrm{op}}$
for $B_1$ with the variables interchanged. Set
\[
              H=G\cap B_1\cap B_1^{\mathrm{op}},\qquad K=Z^2.
\]
Since $R(B_1)=L(B_1^{\mathrm{op}})=1$, the values of $G\cap B_1$ and
$G\cap B_1^{\mathrm{op}}$ are $(1/6,1/3)$ and $(1/3,1/6)$, respectively.
In the latter computation for $R$, the factor $1_C$ uses block zero
of the inner variable and $B_1^{\mathrm{op}}$ uses block one,
so the finite integrations factor as before. Thus $h=(1/6,1/6)$.

The support argument above $G$ gives $E_1(G)=E_2(G)$.
Now $G\cap B_1^{\mathrm{op}}\subseteq C_2\subseteq E_2(G)$,
so $L(C_2)=1/3$. Hence $E_1(C_2)=E_1(G)$, since the nested
opens $C_2\subseteq E_1(G)$ have equal first value. Thus
$F=E_1(G)$ is fixed by both operators, giving
\[
                         c=d=e=1/3.
\]
Here $T_k=F\ne K$ for all $k\ge1$. Theorem~\ref{paths} gives
all the claimed chains and a countably infinite minimal failure.
The latter differs from the chain of Proposition~\ref{fence}(a),
which remains unselectable after deleting any one point below its top.
A minimal three-point chain is
\[
                  (1/3,1/6)<(1/3,1/3)<(1,1/3).
\]
Any two points have nested realizations. Following both steps
leaves the bound at $E_1(G)$, whose first value is only $1/3$.

By contrast, for the earlier lower bound $H=G\cap B_1$ one has
$G\subseteq C_2\subseteq E_2(G)$ and the same $c,d,e$, but
$d=h_2$. Also $C_1\subseteq E_1(G)$, so $R(C_1)=h_2$.
Only size two occurs among finite minimal failures.
Proposition~\ref{fence}(a) still gives a countable chain on which
every finite subset admits a selection but the chain does not.

\subsection{Linear orders on infinite sets}\label{infiniteorders}

The finite marginals give a precise interpretation even for orders
that are not well-orders. Let $I$ be any set and
let $\mathcal L(I)$ denote the space of linear orders
on $I$, with basic neighbourhoods given by agreement on a finite set.
It is compact as a closed subspace of $\{0,1\}^{I\times I}$.
For this subsection write $\iota_F:Z^F\to Z^I$ for padding by
bottoms outside a finite set $F\subseteq I$. For an order $\prec$
define
\begin{equation}\label{countorder}
 J_{\prec}(A)=\sup_{F\subseteq I\ {\rm finite}}
         I_{\prec|F}(\iota_F^{-1}(A))
                  \qquad (A\in\sigma(Z^I)).
\end{equation}
Here the finite integral uses $\gamma$ in each position, in the
order induced on $F$. The term for the empty set is evaluation at
the bottom tuple, with the unique probability on the empty product.
Enlarging $F$ can only increase the value,
since each additional variable replaces a bottom. Thus $J_{\prec}$
is a continuous probability valuation. For events depending on
finitely many variables it gives exactly the corresponding finite
integral. These finite marginals determine $J_{\prec}$ uniquely.
Indeed, for the projections $p_F:Z^I\to Z^F$,
\[
              A=\bigcup_{F\ {\rm finite}}p_F^{-1}(\iota_F^{-1}(A))
\]
is a directed union, since $\iota_F p_F z$ increases to $z$.

\begin{theorem}\label{infinite}
For countably infinite $I$, the functions
$\prec\,\mapsto J_{\prec}(A)$ obtained from Scott opens $A$
are exactly the zero function and all lower semicontinuous functions
$\mathcal L(I)\to (0,1]$. On this range, ordered pointwise, the
realizing open can be chosen by a Scott-continuous map preserving
binary meets. For uncountable $I$, some strictly positive lower
semicontinuous functions cannot be realized.
\end{theorem}
\begin{proof}
\emph{Countably many coordinates.}
Each term of \eqref{countorder} is locally constant in the order.
A nonempty $A$ contains a finite truncation of the top, so full
support gives positivity in every order. The proposed range
is closed under pointwise directed suprema and binary minima.
Suppose now that $I$ is countably infinite.

Enumerate the unordered pairs of distinct elements of $I$ as
$e_0,e_1,\ldots$. Write $p_{k,\rho}:Z^I\to Z^2$ for projection
onto the two coordinates in $e_k$, listed in the linear order $\rho$.
For $0\le t\le 1$ set
\[
 U_{k,\rho}(t)=p_{k,\rho}^{-1}(T_{2^{-k}t}),\qquad
 D_\rho(t)=\bigcup_{k\ge0}U_{k,\rho}(t),\qquad
 g_\rho(t)=J_\rho(D_\rho(t)).
\]
By Lemma~\ref{binary}, $J_\rho(U_{k,\rho}(t))=2^{-k}t$.
For $t>0$, every order that reverses that pair assigns value one
to $U_{k,\rho}(t)$. By modularity, enlarging one member of a finite union
increases the value of the union by at most the increase for that
member. Hence $g_\rho$ is increasing and $2$-Lipschitz, with
$g_\rho(0)=0$ and $g_\rho(1)=1$ (use $k=0$). For fixed $t$, the
value of the union for $k<N$ depends only on the order of the
finitely many coordinates used, with uniform error
at most $\sum_{k\ge N}2^{-k}$. Thus $\rho\mapsto g_\rho(t)$ is continuous.

For a target $h$ in the stated range put
\[
 A(h)=\bigcap_{\rho\in\mathcal L(I)}
        \bigcup_{\substack{t\in\mathbb Q\cap(0,1)\\g_\rho(t)<h(\rho)}}
                       D_\rho(t).
\]
For $z\in A(h)$ and each $\rho$, choose $k,t$ with
$z\in U_{k,\rho}(t)$ and $g_\rho(t)<h(\rho)$. These witnesses
work on an open neighbourhood of $\rho$ on which the order of
$e_k$ is fixed. Compactness gives finitely many such neighbourhoods
covering $\mathcal L(I)$. Intersecting the corresponding finitely
many opens in $Z^I$ gives a neighbourhood of $z$ inside $A(h)$.
Thus $A(h)$ is Scott open despite the intersection over all
orders. If $h=\sup_j h_j$ for a directed
family, choose at each $\rho$ a witness and an index $j$ for
which $g_\rho(t)<h_j(\rho)$. Now form the neighbourhoods using
these $h_j$, take a finite subcover and choose a common upper
bound for its finitely many indices. Then $z$ belongs to the
realizing open for that index. This proves preservation of directed suprema. Binary
meets are preserved because at each order the inner union depends
monotonically on the single number $h(\rho)$.

Clearly $A(0)=\varnothing$. For positive $h$ fix an order $\pi$.
At $\pi$, the eligible $g_\pi(t)$ have supremum $h(\pi)$
because $g_\pi$ is continuous, takes every value from zero to
one and the rationals are dense. The inner union at $\pi$ has
$J_\pi$-value $h(\pi)$ by directed continuity. This gives the upper bound.
For the reverse, fix an eligible rational $t$ at $\pi$ and a finite
set $F$ of pair indices. Choose a finite $E\supseteq F$ such that
$g_\rho(t)<h(\rho)$ whenever $\rho$ agrees with $\pi$ on the
pairs indexed by $E$. Take a rational $0<u<\min h/2$, possible
by compactness and lower semicontinuity. Then $g_\rho(u)<h(\rho)$
for every $\rho$. With $\pi^{\rm op}$ the reverse order, put
\[
 M=\bigcap_{k\in E}U_{k,\pi^{\rm op}}(u).
\]
We have $J_\pi(M)=1$ and
$M\cap\bigcup_{k\in F}U_{k,\pi}(t)\subseteq A(h)$.
Indeed, an order agreeing on $E$ can use $t$, and any other
order can use $u$ at a reversed pair. Intersecting with $M$
costs no $J_\pi$-value. Taking the supremum over $F$ gives
$J_\pi(A(h))\ge g_\pi(t)$, and then taking the supremum over
eligible $t$ proves equality.

\emph{Uncountably many coordinates.}
For uncountable $I$, identify a subset $B$ of $I$ with
$\omega_1\times\{0,1\}$ and put $C=I\setminus B$. Fix an order
$\pi$ putting $C$ before $B$ and ordering $B$ lexicographically.
Consider the function equal to $1/2$ at $\pi$ and to one elsewhere.
It is lower semicontinuous because $\{\pi\}$ is closed.

Suppose a Scott open $A$ realizes it. For each $\alpha<\omega_1$
reverse just the adjacent pair indexed by $\alpha$ to obtain
$\pi_\alpha$. By \eqref{countorder} there is a finite $F_\alpha$
with
\[
 A_\alpha=p_{F_\alpha}^{-1}(\iota_{F_\alpha}^{-1}(A))
 \subseteq A,\qquad J_{\pi_\alpha}(A_\alpha)>3/4.
\]
Both points of the reversed pair must belong to $F_\alpha$,
since otherwise the finite orders agree and
$J_{\pi_\alpha}(A_\alpha)=J_\pi(A_\alpha)\le1/2$.
On an uncountable subfamily the sets $F_\alpha\cap B$ have a
common pairwise intersection $R$. Indeed, first fix their common
size and argue by induction. If some point occurs uncountably often,
remove it on that subfamily and apply induction. Otherwise one can
choose disjoint sets recursively for $\omega_1$ steps, excluding
at most countably many indices at each step. The disjoint sets
$P_\alpha=(F_\alpha\cap B)\setminus R$ may all be taken to follow
$R$, since every proper initial segment of $B$ is countable.
We may also discard the finitely many reversed pairs meeting $R$.

Use $D=C\cup R$ as the common outer set of coordinates, with
$\lambda=J_{\pi|D}$. For fixed outer variables let $a_\alpha$ and
$b_\alpha$ denote the values of the section of $A_\alpha$ over
$P_\alpha$ in orders $\pi$ and $\pi_\alpha$, respectively.
Both functions depend on just finitely many outer coordinates,
so the finite marginal identity gives
$\int b_\alpha\,d\lambda>3/4$. The support criterion gives
\[
 \lambda\{a_\alpha>0\}=\lambda\{b_\alpha>0\}
          \ge\int b_\alpha\,d\lambda>3/4.
\]
Taking thresholds $1/m$ and using directed continuity, then
uncountability, gives a common $\delta\in(0,1)$ with
$\lambda(\{a_\alpha>\delta\})>3/4$ for infinitely many $\alpha$.

Choose $n$ of these indices, writing $a_1,\ldots,a_n$ for the
corresponding functions. For fixed outer variables, intersection
values factor over the disjoint sets of remaining coordinates.
Even if the sets interlace in the order, each integration changes
only its own factor and the other factors come out by homogeneity.
Thus by finite inclusion-exclusion and the arithmetic--geometric
mean inequality, the inner value of the union in order $\pi$ is
\[
 1-\prod_{i=1}^n(1-a_i)
 \ \ge\ \frac1n\sum_{i=1}^n\bigl(1-(1-a_i)^n\bigr)
 \ \ge\ \frac{1-(1-\delta)^n}{n}
             \sum_{i=1}^n 1_{\{a_i>\delta\}} .
\]
The first expression is the section value of an open union and
the last is a sum of weighted open indicators. Integrating these
two Scott-continuous functions gives
$J_\pi(A)\ge(3/4)(1-(1-\delta)^n)$, a contradiction for large $n$.
\end{proof}

\section{The range under restrictions of a fixed pair}\label{components}

Theorem~\ref{range}(iii) varies the event. Here we fix $W$ and use the pair
$(\mu,\beta)$ constructed in Section~\ref{extensions} for $0<p<1$.
Write $L_{A,B},R_{A,B}$ for the two values on $W$ under the
normalized restrictions of Section~\ref{recovery}. Write $\sigma_+(X)$
and $\sigma_+(Y)$ for the Scott opens of positive $\mu$- and
$\beta$-value, respectively, and $\mathcal C_+(Y)$ for the Scott
closed sets of positive $\beta$-value. For Scott closed $B\subseteq Y$,
we put $\beta(B)=1-\beta(Y\setminus B)$.

\begin{theorem}\label{fixed}
Replacing either $\mu$ or $\beta$ alone by any normalized nonzero
additive component leaves the pair $(p,1)$ unchanged. Allowing both
replacements gives exactly $(0,1]\times\{1\}$.

More precisely, there are $A_*\in\sigma_+(X)$ and
$B_*\in\mathcal C_+(Y)$ with $L_{A_*,B_*}=1$ such that
\[
\begin{aligned}
 \{L_{A,B_*}: A\in\sigma_+(X)\}
  &=\{L_{A_*,B}:B\in\mathcal C_+(Y)\}=(0,1],\\
 \{L_{A_*,U}: U\in\sigma_+(Y)\}
  &=\{L_{A,U}:A\in\sigma_+(X),\ U\in\sigma_+(Y)\}=(0,1).
\end{aligned}
\]
For each fixed $U\in\sigma_+(Y)$,
$\inf_{A\in\sigma_+(X)}L_{A,U}>0$. In all cases $R=1$.
\end{theorem}

A related question for ordinary product measure asks whether an
event meets every positive measurable rectangle in positive measure.
Erd\H{o}s and Oxtoby \cite[Theorem~1, p.~92]{eo} treat events defined
by a difference of real variables. In the square of a probability space, a
measurable set of positive product measure has relative measure
arbitrarily close to one in suitable measurable rectangles
\cite[Lemma~2]{dh}. Theorem~\ref{fixed} allows one side to be fixed in
advance and records both orders of integration on the same Scott
open event. Order dependence occurs even for countably additive
probabilities in Fremlin's example \cite[Example~252L]{fremlin}.
On the first uncountable ordinal with the countable--cocountable
probability, the order relation is not jointly measurable. It has countable initial sections and
cocountable final sections. Its iterated
values are zero and one, a pair excluded for Scott opens by the
support criterion. The Wald game \cite[Examples~3.1 and~3.3]{fv}
gives the same separation with finitely additive probabilities
vanishing on finite sets.

\begin{proof}
The assertion about one replacement was proved in
Section~\ref{recovery}. Every normalized component of $\mu$
still gives each $W^V$ value one. Hence $R$ stays one after
both replacements and $L$ is positive by the support criterion.
It remains to prove the assertions about restrictions.

\emph{Reading the restrictions on the compact spaces.}
Write $r=1-p$. For a Scott open $B\subseteq Y$ put
$\widehat B=\Psi(B)$, and for a Scott closed $B$ put
$\widehat B=\Xi\setminus\Psi(Y\setminus B)$. The eventual inverse
image in Lemma~\ref{stability} respects finite Boolean operations,
so $\kappa(\widehat B)=\beta(B)$ and, for $\beta(B)>0$,
\[
 h_B(x):=\beta_B(E_x)=
 \frac{\kappa\{z\in\widehat B:x\notin F_z\}}{\beta(B)} .
\]

For an ordinary Borel set $C\subseteq T$ put
$w_C(z)=\lambda(C\setminus F_z)$. Both $w_C$ and $h_B$ are
continuous in the ordinary topologies, and
\begin{equation}\label{rect}
       \beta(B)\int_C h_B\,d\lambda
             =\int_{\widehat B}w_C\,d\kappa .
\end{equation}
Indeed, the open relation $x\notin F_z$ is an increasing union
of finite unions of clopen rectangles in $T\times\Xi$. At each
finite stage, partitioning into disjoint clopen rectangles gives
the identity by summation. Monotone convergence gives \eqref{rect}.
The section measures $w_C$ and $\beta(B)h_B$ are increasing
limits of locally constant functions. Each is lower semicontinuous.
The same holds for the complementary, unnormalized section measures,
and
\[
 w_C+w_{T\setminus C}=p,\qquad
 \kappa\{z\in\widehat B:x\notin F_z\}
 +\kappa\{z\notin\widehat B:x\notin F_z\}=p.
\]
Thus both section measures are continuous, including when the
complementary restriction has zero mass.

For a nonempty ordinary clopen $C$ put
\[
 H_C=\{D\in X:T\setminus\{x\}\in D\ \text{for all }x\notin C\}.
\]
This is Scott open by the compact image argument in the proof of
Theorem~\ref{main}. Since $e^{-1}(H_C)=C$ and $m$ agrees with
$\lambda$ on ordinary opens, $\mu(H_C)=\lambda(C)$ and the left
side of \eqref{rect} equals $\lambda(C)\beta(B)L_{H_C,B}$ by
integration over the open levels of $h_B$.

For $z=(y,u)$ write $P_n(z)=u+Q_{y,n}$ and
$\delta_n=\epsilon_n+1/D_n$. By Section~\ref{extensions},
\[
 \lambda(P_n(z)\setminus F_z)\le\delta_n,\qquad
 \kappa\{z:x\in P_n(z)\setminus F_z\}\le\delta_n .
\]
For the second bound, averaging $1_{\{x\in P_n(z)\}}$ over the
prefixes of $u$ at fixed $y$ gives $\lambda(Q_{y,n})$. Average
over $y$ and subtract $\kappa\{z:x\in F_z\}=r$.

\emph{One pair of restrictions giving the upper endpoint.}
Choose $N$ with $\delta_N<p$ and $1/D_N<r$. Among points in
distinct length-$N$ cylinders choose $x_1,\ldots,x_k$ with $k$
as large as possible subject to
\[
       B_*=Y\setminus\bigcup_{i=1}^k E_{x_i},
       \qquad \beta(B_*)>0 .
\]
One point is possible since $r>0$. We have $k<D_N$, since
$z\in\widehat B_*$ implies $x_i\in F_z$ for all $i$, while
$P_N(z)$ is a union of length-$N$ cylinders of measure at most
$r+\delta_N<1$. Take an unused cylinder $C$ of length $N$ and
put $A_*=H_C$. Maximality gives $h_{B_*}(x)=1$ at every $x\in C$,
so $L_{A_*,B_*}=1$. On the other hand $h_{B_*}(x_1)=0$.
Taking $H_J$ for cylinders $J$ shrinking to $x_1$ makes
$L_{H_J,B_*}$ tend to zero by continuity of $h_{B_*}$.

\emph{Keeping $A_*$ fixed.}
Write $c=\lambda(C)=1/D_N$. The function $w_C$ has essential
supremum $c$ by \eqref{rect} at $B_*$. Its essential infimum is zero.
Indeed, $\kappa$ has full support on $\Xi=K\times T$. Each
allowed finite block pattern has positive probability, and the
independent remaining constraints have probability at least
$\nu(K)>0$. Take $y$ with all bits zero and $u\in C$.
Then $Q_y$ is an initial segment of $T$ in lexicographic order
by its prefix definition. Its measure $r$ exceeds that of the
initial cylinder $C-u$, so it contains $C-u$. Thus $w_C(y,u)=0$,
and the assertion follows by continuity.

For $G=C$ or $T\setminus C$ we can approximate $w_G$ in
$L^1(\kappa)$ by finite point tests. Take one $x_J$ in each
length-$n$ cylinder $J\subseteq G$, $n\ge N$, and put
\[
 H_{n,G}(V)=D_n^{-1}\sum_J1_{E_{x_J}}(V),\qquad
 h_{n,G}(z)=D_n^{-1}\sum_J1_{\{x_J\notin F_z\}} .
\]
Applying $\Psi$ to $\{H_{n,G}>t\}$ gives
$\{h_{n,G}>t\}$, by finite unions and intersections.
Replacing $F_z$ by $P_n(z)$ gives $\lambda(G\setminus P_n(z))$
in both $h_{n,G}$ and $w_G$. The two error bounds therefore give
$\int|h_{n,G}-w_G|\,d\kappa\le2\delta_n$.

For $t$ below the essential supremum of $w_G$, the open test
$\{H_{n,G}>t\}$ has value bounded away from zero for large $n$.
Indeed choose $t'>t$ with $\kappa\{w_G>t'\}>0$ and use the
$L^1$ bound. On its inverse image the conditional mean of $w_G$
is at least $t-2\delta_n/\kappa\{h_{n,G}>t\}$.
By \eqref{rect}, $L_{A_*,B}$ is the conditional mean of $w_C/c$
on $\widehat B$. Take $G=C$ and let $t$ increase to $c$ to obtain
supremum one over open restrictions. Take $G=T\setminus C$ and let
$t$ increase to $p$ to obtain infimum zero, since
$w_{T\setminus C}=p-w_C$. For each $t>0$ the closed tests
$\{H_{n,C}\le t\}$ also have values bounded away from zero for
large $n$, by comparison with $\{w_C<t/2\}$. On their inverse images
the conditional mean of $w_C$ is at most $t+o(1)$ as $n\to\infty$.
This gives infimum zero over closed restrictions.

\emph{Why open restrictions miss the endpoints.}
For every nonempty Scott open $U\subseteq Y$, the open set
$\Psi(U)$ is dense in $\Xi$. Indeed, choose a stabilizing index
$A$ for $U$ in Lemma~\ref{stability} and cover $J_A$ by boxes
$Q(k,S^k)$ as in Section~\ref{blocks}. Given any $(y,u)\in\Xi$,
keep $u$ and an arbitrarily long prefix of $y$. On every remaining
block $n$ put ones exactly at the letters
\[
                    \left(\bigcup_{k\le n}S_n^k\right)-u_n .
\]
For a sufficiently long prefix this is allowed in $K$, since
$r_{n,n}/b_n<2^{-n-2}\le\sqrt{a_n}$ for all large $n$ by
\eqref{width}, the choice of $b_n$ and the eventual bound $a_n\ge s_n$.
For the resulting $z$, each $x\in J_A$ satisfies $x_n\in S_n^k$
eventually for some fixed $k$. Thus $q(z)_n(x_n)=1$ eventually,
so $x\notin R_{q(z)}$ and hence $x\notin F_z$. This gives
$g_A(z)=T\in U$, so $z\in\Psi(U)$.

Now $\Psi(E_x)$ is open of measure $p>0$. Its intersection with
$\Psi(U)$ has positive measure by density and full support.
Thus $h_U$ is positive everywhere and has a positive minimum $a$
on $T$. For $s<a$ the open $\{D:\beta_U(D)>s\}$ has full
$\mu$-value, hence full value under every normalized component.

At the other endpoint put $Z_U=\{x:h_U(x)=1\}$, an ordinary closed
set. By \eqref{rect} with $C=Z_U$ and $B=U$,
\[
            \int_{\Psi(U)}(\lambda(Z_U)-w_{Z_U})\,d\kappa=0 .
\]
The integrand is continuous and nonnegative. If it were positive
somewhere, it would be bounded below by a positive constant on a
nonempty open set, which meets $\Psi(U)$ in a set of positive
measure. Hence $w_{Z_U}=\lambda(Z_U)$ everywhere. Since $h_Y=p$, taking
$B=Y$ in \eqref{rect} gives $\lambda(Z_U)=p\lambda(Z_U)$, so $\lambda(Z_U)=0$.
Consequently
\[
 \mu\{D:\beta_U(D)>s\}=m\{h_U>s\}=\lambda\{h_U>s\}\longrightarrow0
                 \quad(s\uparrow1).
\]

For any normalized component $\xi$ with $b\xi$ a summand of $\mu$
and $b>0$, the corresponding level mass is at most the
$\mu$-value divided by $b$. Hence for some $0<s<1$ the first
integral satisfies
\[
 a\le L\le s+(1-s)\xi\{D:\beta_U(D)>s\}<1 .
\]

There need be no uniform gap below one. For $U=E_x$ we have
$h_U(x)=1$, and cylinders shrinking to $x$ give first values
tending to one.

\emph{Interpolation.}
Neither $\mu$ nor $\beta$ has a positive multiple of a zero-one
probability valuation as an additive component. For $\mu$ the
$H_J$ of a given length have union of full value and individual
values $1/D_n$. A zero-one summand after normalization would give
one to at least one $H_J$ at each length. Its original mass would
therefore be at most $1/D_n$ for every $n$. For $\beta$ suppose
the normalized summand is $\rho$ and take $V$ in its support.
Then $\rho(E_x)=1$ for $x\in V$. Since $m(V)=1$, the first value
with $\mu$ is one, contradicting the one-sided value $p$.

Scalar interpolation in Section~\ref{allorders} joins each positive
open to the whole space by nested opens parametrized by mass.
Keep the two endpoints, insert dyadic intermediate masses recursively
and take increasing unions at the remaining masses. To join a
positive closed set to the whole space, interpolate from the empty
set to its open complement, take complements and reverse the
parameter. For either family, two nested restrictions of masses
$s\le t$ differ before normalization by a positive component of
mass $t-s$. The corresponding unnormalized first integrals thus
differ by at most $t-s$, since the integrand is bounded by one.
Dividing by the positive mass gives a continuous path of values
to $p$ by the one-sided assertion. The endpoint
calculations now give all three ranges.
\end{proof}

The three ranges with $A_*$ or $B_*$ fixed in
Theorem~\ref{fixed} persist if that fixed normalized restriction
$b\xi+\xi'$ is replaced by any normalized nonzero component
$\xi$ ($b>0$). Indeed, the
new first value $L'$ satisfies $bL'\le L$ and $b(1-L')\le1-L$
by additivity. Hence both endpoint approximations and attainment
of one are preserved. The exclusions still apply, and interpolation
again leads to $p$ since $\xi$ is a normalized component of the
original law.

\section{Concluding remarks}\label{endsec}

The counterexample separates two questions about the topological
product valuation. Its values on product opens are fixed by the
marginals and the rectangle formula. Its extension to Scott opens
of the ordered product can depend on the order of integration.
For the fixed pair $(\gamma,\gamma)$, even the convex combinations
of $L$ and $R$ give a continuum of distinct such extensions, all
with the same marginals. Theorem~\ref{range} determines how far
apart the two canonical extensions can be on a single event.

The extension of an individual valuation to a measure is a
different issue. In Theorem~\ref{main}, $\alpha_p$ has a Borel
extension and is noncentral. The valuation $\mu$ is noncentral
and has no Borel extension. The point-continuous example in
Section~\ref{recovery} is central and has no Borel extension.
Two natural questions remain for these constructions.

\begin{enumerate}
\item Can two continuous probability valuations on dcpos fail to
commute if \emph{both} admit Borel probability extensions on their
Scott spaces?
\item Which dcpos $Q$ have the property that every continuous
probability valuation on $Q$ is central? By Section~\ref{prelim}
one may test just the membership relation on
$\sigma(Q)\times Q$. Core-compactness of $\Sigma Q$ suffices
by \cite{central}, and a characterization in terms of the order
on $Q$ would refine the positive cases of the Jones--Plotkin
problem. For instance, every probability valuation on Johnstone's
dcpo is central. By \cite[Theorem~3.4 in the preprint]{glj} it is a countable
weighted sum of point valuations and the valuation assigning one
to each nonempty Scott open. The latter is point-continuous,
since a single point of the open witnesses its value. Centrality
passes from finite partial sums to their directed supremum by
Lemma~\ref{integration}.
\end{enumerate}

\section*{Declaration of generative AI assistance}
During the preparation of this manuscript, the authors used ChatGPT (OpenAI) for language editing, organization of the exposition, literature cross-checking, and assistance with developing and checking mathematical arguments. After using this tool, the authors reviewed and edited the content as needed, independently checked all mathematical statements, proofs and references, and take full responsibility for the content of the publication.

\section*{Data availability}
The results are theoretical and do not rely on external datasets.

\section*{Conflict of interest}
The authors declare no conflict of interest.

\setlength{\bibsep}{4pt plus 0.5pt minus 0.2pt}

\end{document}